\documentclass{tmsce}
\usepackage{amsmath, amssymb, amscd, amsthm, amsfonts}
\usepackage{graphicx}
\usepackage{hyperref}
\usepackage{algpseudocode}
\usepackage{algorithm}
\usepackage{array} 
\usepackage{booktabs} 
\usepackage{caption}  
\usepackage{multirow} 
\usepackage{makecell}
\usepackage{dsfont}
\usepackage{unicode-math}
\usepackage{appendix}
\usepackage{comment}
\usepackage[dvipsnames]{xcolor}

\hypersetup{
    colorlinks=true,
    allcolors=Dandelion
}

\title{Efficient Projection onto the Intersection of Structured Polyhedra and a Hyperplane}

\authors{%
  \begin{tabular}[t]{c@{\hspace{8.0em}}c}
    Haotian Wu$^{\ast}$ & Lijun Ding$^{\dagger}$
  \end{tabular}%
}
\affiliation{}

\DeclareMathOperator*{\argmin}{arg\,min}
\DeclareMathOperator*{\argmax}{arg\,max}
\newcommand{\clip}{\operatorname{clip}}

\newcommand{\keywords}[1]{\textbf{Keywords:} #1}

\theoremstyle{plain}
\newtheorem{theorem}{Theorem}
\newtheorem{lemma}{Lemma}
\newtheorem{proposition}{Proposition}

\newtheorem{remark}{Remark}
\newtheorem{example}{Example}

\usepackage{float}
\begin{document}
\maketitle
\renewcommand{\thefootnote}{\fnsymbol{footnote}}

\footnotetext[1]{Department of Industrial Engineering \& Operations Research, University of California, Berkeley, CA 94720, USA (\href{mailto:mathis\_wu@berkeley.edu}{mathis\_wu@berkeley.edu})}
\footnotetext[2]{Department of Mathematics, University of California, San Diego, CA 92093, USA (\href{mailto:l2ding@ucsd.edu}{l2ding@ucsd.edu})}

\abstract{We study the problem of projecting a point onto the intersection of a polyhedron and a hyperplane, which has numerous applications in operations research and machine learning. By analyzing the Karush–Kuhn–Tucker (KKT) conditions, we show that the problem reduces to a scalar root-finding problem for the Lagrange multiplier associated with the hyperplane.  We identify three oracles that enable numerous root-finding methods, including bisection: a projection oracle onto the polyhedron, a feasibility oracle checking the nonemptiness of the intersection, and a bound oracle that provides an initial interval for the Lagrange multiplier. We show that these oracles are available for many polyhedra with structured or unstructured hyperplanes, including the box-constrained monotone cone. Finally, we show how our framework enables an efficient implementation of a two-cut proximal bundle method both theoretically and numerically, and we provide box--hyperplane projection benchmarks. }

\noindent\keywords{Projection method; Structured polyhedron; Pool-adjacent-violators; Proximal bundle method}

\section{Introduction}
\label{sec:introduction}
Let $\mathcal{P} := \{x\in \mathds{R}^n \mid Cx\leq d \}$ be a nonempty polyhedron and $a\in\mathds{R}^n\setminus\{\mathbf{0}_n\}$ and $b\in\mathds{R}$, where $C \in \mathds{R}^{m \times n}$ and $d \in \mathds{R}^m$.  
We consider the problem of projecting a vector $v\in\mathds{R}^n$ onto the intersection of $\mathcal{P}$ with a hyperplane defined by $(a,b)$: 
\begin{equation}\tag{P}
\begin{aligned}
\text{minimize}\quad & \frac{1}{2} \|x - v\|^2 \nonumber\\
\text{subject to}\quad & \langle a,x\rangle = b, \quad x \in\mathcal{P}.\label{primal:gen}
\end{aligned}
\end{equation}
The above problem appears in many applications with structured $(a,b)$ (e.g., the all-ones vector and one), including isotonic regression \cite{Brunk1973, Best1990}; Lasso regression \cite{Duchi2008, dai2023}; measure learning \cite{kyrillidis2013}; portfolio optimization \cite{kyrillidis2013}; and ordered weighted $\ell_1$ (OWL) norm ball problems \cite{zeng2015, bogdan2013, bogdan2015}.

\begin{figure}[htbp]
    \centering    \includegraphics[width=0.75\linewidth]{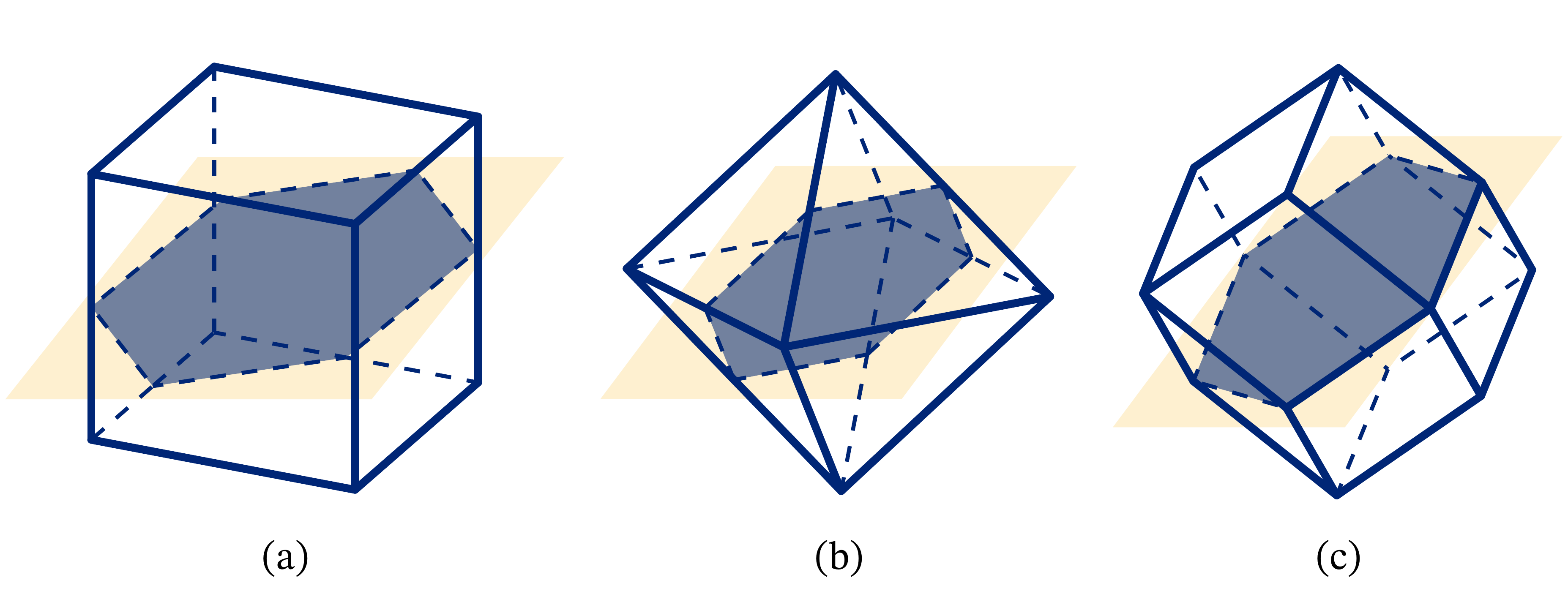}
    \caption{Examples of polyhedra intersected by a plane. 
    (a) $\mathcal{P}_1 = [0,1]^3$. 
    (b) $\mathcal{P}_2 = \{x\in\mathds{R}^3 \mid |x_1|+|x_2|+|x_3|\le 1\}$. 
    (c) $\mathcal{P}_3 = \{x\in\mathds{R}^3 \mid |x|_{(1)}+|x|_{(2)} \leq 1\}$. 
    Each polyhedron is cut by a hyperplane $\langle a, x\rangle = b$.}
    \label{fig:polyhedra}
\end{figure} 
Though for structured $(a,b)$, \eqref{primal:gen}  may admit a closed-form solution and can be solved quickly, some critical applications of \eqref{primal:gen} admit unstructured $(a,b)$, e.g., the proximal bundle method—a powerful method for nonsmooth optimization (see Section \ref{sec:bundle}), motivating a computational framework for solving   \eqref{primal:gen}  in general.

\noindent \textbf{Our contribution.} Given the above discussion, our contribution is fourfold:
\begin{itemize}
    \item[(1)] In Section \ref{sec:root-finding}, we build a general root-finding framework for solving \eqref{primal:gen}  by identifying the three key oracles; in other words, once the three oracles are available, one can compute the solution of \eqref{primal:gen} quickly in terms of oracle calls. 
    \item[(2)] In Sections \ref{sec:examples} and \ref{sec:special}, we develop efficient implementations of the three oracles for many $\mathcal{P}$ and structured or unstructured $(a,b)$, demonstrating the broad applicability of the framework. 
    \item[(3)] In Section \ref{sec:bundle}, we apply our framework to solve the proximal subproblem of a two-cut proximal bundle method, which is not in the form of  \eqref{primal:gen}, demonstrating the power of the framework.
    \item[(4)] In Section \ref{sec:experiments}, we present numerical experiments, demonstrating the practical effectiveness of our framework.
\end{itemize}
We note that our framework is not restricted to the setting where $\mathcal{P}$ is polyhedral. We focus on the polyhedral case due to its simplicity and frequent presence in applications. 
Notation used throughout the paper is summarized in
Appendix~\ref{app:notation}.

\section{A Root-Finding Framework}
\label{sec:root-finding}
In this section, we first show how to reduce \eqref{primal:gen} to a root-finding problem via the Lagrangian and duality. 
We then distill the necessary oracles of $\mathcal{P}$ so that many root-finding methods can be quickly implemented. 

\subsection{Root-Finding Reduction via Lagrangian and Duality}

For \eqref{primal:gen}, introduce a Lagrange multiplier $\theta\in\mathds{R}$ for the equality constraint and form the Lagrangian
\begin{equation}
\mathcal{L}(x,\theta) := \frac{1}{2}\|x-v\|^2 + \theta(\langle a,x \rangle - b),\quad x\in\mathcal{P},\;\theta\in\mathds{R}. \label{lagrangian}
\end{equation}
Given a fixed $\theta$, it is quickly verified that $ \min_{x\in \mathcal{P}}\mathcal{L}(x,\theta)$ is equivalent to projecting $v-\theta a$ onto $\mathcal{P}$. 

Denote such a projection by 
$
x(\theta) := \symbf{\Pi}_{\mathcal{P}}(v - \theta a).
$ Assuming \eqref{primal:gen} is feasible, using the KKT conditions of \eqref{primal:gen}, we see $x^\star$ solves the problem \eqref{primal:gen} if and only if there exists $\theta^\star\in\mathds{R}$ such that
$x^\star = x(\theta^\star)$ and $\langle a,x^\star \rangle = b,$ which  further reduces to the scalar equation
\begin{equation}
\phi(\theta) := \langle a,x(\theta) \rangle - b = 0. \label{f_eq_gen}
\end{equation}
Solving \eqref{primal:gen} therefore becomes a one-dimensional root-finding problem for the function $\phi$.
We collect a few critical properties of $\phi$ for fast root finding in the following lemma. 
\begin{lemma}\label{lem:f_properties}
The function $\phi$ is continuous,  non-increasing, and piecewise affine.
\end{lemma}
\begin{proof}
\textit{a. Continuity:} The projection onto a closed convex set is $1$-Lipschitz, so $x(\theta)=\symbf{\Pi}_{\mathcal{P}}(v-\theta a)$ is continuous; hence $\phi(\theta)=\langle a,x(\theta) \rangle-b$ is continuous.\\  
\textit{b. Non-increasing:} For $\theta_1<\theta_2$, by monotonicity of the projection,
\[
\langle x(\theta_1)-x(\theta_2),(v-\theta_1 a)-(v-\theta_2 a)\rangle\ge 0
\;\implies\; \langle(\theta_2-\theta_1)a, x(\theta_1)-x(\theta_2)\rangle \ge 0.
\]
Since $\theta_2-\theta_1>0$, we get $\langle a, x(\theta_1)\rangle \ge \langle a, x(\theta_2)\rangle$, i.e., $\phi(\theta_1)\ge \phi(\theta_2)$.\\  
\textit{c. Piecewise affine:} $\symbf{\Pi}_{\mathcal{P}}$ is piecewise affine on $\mathds{R}^n$ because $\mathcal{P}$ is a polyhedron. The map $\theta\mapsto v-\theta a$ is affine, so $x(\theta)$ is piecewise affine in $\theta$; therefore $\phi$ is piecewise affine.
\end{proof}
We note that the reduction of \eqref{primal:gen} to a root-finding problem has appeared in many earlier works for special $\mathcal{P}$ \cite{maculan2003, zeng2015, Roth2025}. Here, we aim to present a streamlined version and identify the computational oracles needed for the root-finding problem.

\begin{algorithm}[h]
\small
\caption{Bisection for solving \eqref{f_eq_gen}}
\label{alg:bisection}
\begin{algorithmic}[1]
\State\textbf{Input:} PO with $\symbf{\Pi}_{\mathcal P}$, BO with
$[\theta_\ell,\theta_u]$, and tolerance $\varepsilon_{\mathsf{tol}}>0$

\State $x\gets\symbf{\Pi}_{\mathcal P}(v-\theta_\ell a)$,\quad
$r_\ell\gets\langle a,x\rangle-b$
\State \Return $(x,\theta_\ell)$ \textbf{if} $|r_\ell|\leq\varepsilon_{\mathsf{tol}}$

\State $x\gets\symbf{\Pi}_{\mathcal P}(v-\theta_u a)$,\quad
$r_u\gets\langle a,x\rangle-b$
\State \Return $(x,\theta_u)$ \textbf{if} $|r_u|\leq\varepsilon_{\mathsf{tol}}$

\State $k\gets1$,\quad
$\theta_k\gets(\theta_\ell+\theta_u)/2$,\quad
$x\gets\symbf{\Pi}_{\mathcal P}(v-\theta_k a)$,\quad
$r_k\gets\langle a,x\rangle-b$

\While{$|r_k|>\varepsilon_{\mathsf{tol}}$}
    \State\textbf{if} $r_k>0$ \textbf{then} $(\theta_\ell,r_\ell)\gets(\theta_k,r_k)$ \textbf{else} $(\theta_u,r_u)\gets(\theta_k,r_k)$

    \State $k\gets k+1$,\quad $\theta_k\gets(\theta_\ell+\theta_u)/2$,\quad
    $x\gets\symbf{\Pi}_{\mathcal P}(v-\theta_k a)$,\quad
    $r_k\gets\langle a,x\rangle-b$
\EndWhile

\State \Return $(x,\theta_k)$
\end{algorithmic}
\end{algorithm}
\subsection{Three Oracles and Complexity of  Root-Finding Algorithms}
To find a root of the non-increasing function $\phi$, typical root-finding methods, such as the bisection method \cite{Richard2005, gautschi2012} or the secant-method variant~\cite{liu2022},
%
%
require (i) $\phi$ to have a root, (ii) a finite interval $[\theta_\ell,\theta_u]$ satisfying $\phi(\theta_\ell)\geq 0\geq \phi(\theta_u)$, and (iii) function evaluations of $\phi$. 
These requirements motivate the following three oracles:\\
\noindent\textit{a. Projection Oracle (PO) for evaluating $\phi$:} For any $z\in\mathds{R}^n$, returns $\symbf{\Pi}_{\mathcal{P}}(z)$. \\
\textit{b. Feasibility Oracle (FO) for determining root existence:} Reports whether \eqref{primal:gen} is feasible.\\
\textit{c. Bound Oracle (BO) for an initial interval:} When \eqref{primal:gen} is feasible, returns a finite interval $[\theta_\ell,\theta_u]$ such that $\phi(\theta_\ell)\geq 0\geq \phi(\theta_u)$.

Feasibility of \eqref{primal:gen} is equivalent to the existence of a root of \eqref{f_eq_gen}. In general, it can be determined whenever a linear optimization oracle over $\mathcal{P}$ is available:\\
\textit{b'. FO'}: Computes the 
%
%
values $m^\star
:=\inf_{x\in\mathcal{P}}\langle a,x\rangle$ and $M^\star:=\sup_{x\in\mathcal{P}}\langle a,x\rangle
$. If $b\notin[m^\star,M^\star]$, report infeasibility; otherwise, report feasibility. 

Even when a closed-form BO is unavailable, PO can be used to expand a trial interval. If feasibility has already been established, start with $R=1$ and double $R$ until $\phi(-R)\geq0\geq\phi(R)$; this procedure terminates because a finite KKT multiplier, and hence a finite root, exists. However, without an independent feasibility certificate, failing to find a sign change in finite time does not certify infeasibility.

\begin{figure}[htbp]
    \centering    \includegraphics[width=0.75\linewidth]{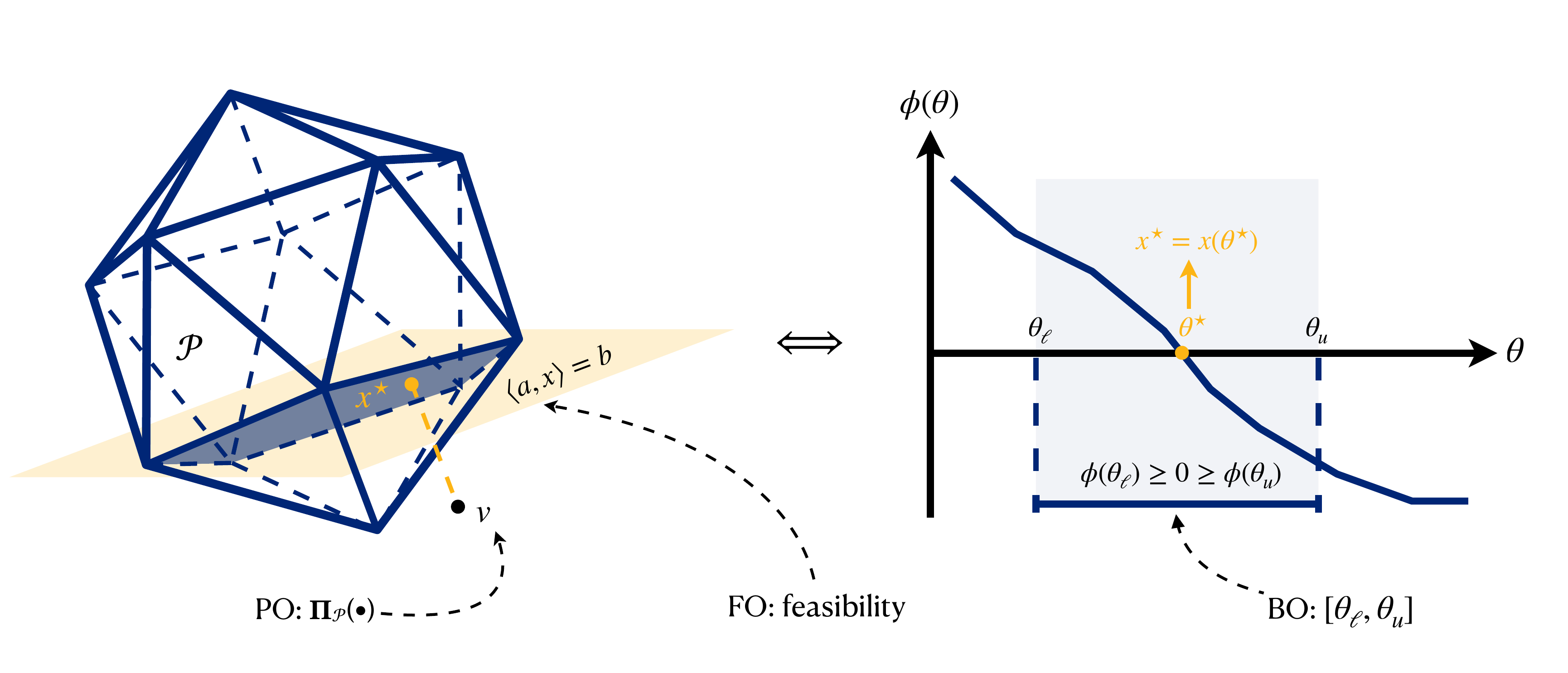}
    \caption{Graphical overview of projecting $v$ onto the intersection of
    $\mathcal P$ and
    $\{x\in\mathds{R}^n\mid\langle a,x\rangle=b\}$.
    The corresponding quadratic program is reformulated as a
    one-dimensional root-finding problem by using three oracles: PO, FO, and BO. A representative case with a unique root is shown.}
    \label{fig:overview}
\end{figure}

Figure~\ref{fig:overview} summarizes the geometric projection problem,
its equivalent root-finding reformulation, and the roles of the three oracles.

To get a concrete sense of the computational efficiency with the three oracles, we recall the bisection method (Algorithm~\ref{alg:bisection}) and its complexity guarantee. In our numerical experiment section, we also consider a secant-method variant, the safeguarded modified secant method (SMSM), which generalizes the method introduced in \cite{liu2022} and offers superior numerical performance. 
We provide its full description and a new convergence guarantee in Appendix~\ref{app:root-finding}.

\begin{theorem}[Global convergence and complexity of bisection]
\label{thm:root-finding-rates}
Assume that $\phi(\theta_\ell)>0>\phi(\theta_u)$ with $\theta_u>\theta_\ell$.
Let $\{\theta_k\}$ be generated by the bisection method, Algorithm~\ref{alg:bisection}. Then, for every \(\varepsilon_{\mathsf{tol}}>0\), there exists $N$ such that \(|\phi(\theta_k)|\le\varepsilon_{\mathsf{tol}}\) for all $k 
\geq N$, where
\[
N=
\max\left\{
1,
\left\lceil
\log_2\left(
\frac{\|a\|^2(\theta_u-\theta_\ell)}{\varepsilon_{\mathsf{tol}}}
\right)
\right\rceil
\right\}.
\]
Moreover, the interval length converges linearly with factor $1/2$.
\end{theorem}
\begin{proof}
By nonexpansiveness of the projection, \(\phi\) is Lipschitz continuous with constant \(\|a\|^2\); applying the standard bisection convergence result (see \cite[Section~4.3.1]{gautschi2012}) to \([\theta_\ell,\theta_u]\) gives \(|\theta_k-\theta^\star|\le(\theta_u-\theta_\ell)/2^k\), hence \(|\phi(\theta_k)|\le \|a\|^2(\theta_u-\theta_\ell)/2^k\), which yields the stated bound after \(N\) midpoint evaluations.
\end{proof}

\subsection{Asymptotic Behavior and Bound Oracle}

In this section, we establish a way to find the finite-bound oracle using the behavior of $x(\theta)$ for large positive or negative $\theta$, which is expected to be constant, 
once the faces $\mathcal{F}_{\min}$ and $\mathcal{F}_{\max}$ defined below are nonempty.

\begin{theorem}\label{thm:asymptotic_gen}
Define $\mathcal{F}_{\min}:=\argmin_{x\in\mathcal{P}}\langle a,x\rangle$ and $\mathcal{F}_{\max}:=\argmax_{x\in\mathcal{P}}\langle a,x\rangle$. If $\mathcal{F}_{\min}$ and $\mathcal{F}_{\max}$ are nonempty, set $\bar{x}:=\symbf{\Pi}_{\mathcal{F}_{\min}}(v)$ and $\hat{x}:=\symbf{\Pi}_{\mathcal{F}_{\max}}(v)$.
Suppose there exist \(\bar\tau,\hat\tau>0\) such that, for all \(x\in\mathcal P\),
\begin{equation}\label{eq: tau_face_condition}
\operatorname{dist}(x,\mathcal F_{\min})
\leq \bar\tau\left(\langle a,x\rangle-m^\star\right),
\qquad
\operatorname{dist}(x,\mathcal F_{\max})
\leq \hat\tau\left(M^\star-\langle a,x\rangle\right).
\end{equation}
Then
\[
\forall \theta \ge \theta_u, \quad \symbf{\Pi}_{\mathcal P}(v-\theta a)=\bar x
\qquad\text{and}\qquad
\forall \theta \le \theta_\ell, \quad \symbf{\Pi}_{\mathcal P}(v-\theta a)=\hat x,
\]
where $\theta_u := \bar\tau\|v-\bar x\|$ and $\theta_\ell := -\hat\tau\|v-\hat x\|$.
\end{theorem}

\noindent\textit{Consequence of Theorem \ref{thm:asymptotic_gen}: Bound Oracle.} If both faces are nonempty and $b\in[m^\star,M^\star]$, then
\[
\phi(\theta_\ell)=M^\star-b\geq0,
\qquad
\phi(\theta_u)=m^\star-b\leq0,
\]
so $[\theta_\ell,\theta_u]$ is a valid bound interval. 

The constants $\bar\tau$ and $\hat\tau$ in Theorem \ref{thm:asymptotic_gen} are guaranteed by Hoffman's lemma. 
\begin{lemma}[Hoffman's Lemma \cite{Hoffman}]\label{lem:hoffman}
Let $\mathcal{Q}=\{x\in\mathds{R}^n\mid Ax\leq q\}$ be a nonempty polyhedron. Then there exists a constant $\tau>0$ such that
\[
\operatorname{dist}(x,\mathcal{Q})
\leq \tau\|(Ax-q)_+\|,
\qquad x\in\mathds{R}^n.
\]
\end{lemma}

\begin{proof}[Proof of Theorem \ref{thm:asymptotic_gen}.]
We prove the statement for $\mathcal{F}_{\min}$; the proof for $\mathcal{F}_{\max}$ is analogous. Let
\[
f(x):=\frac12\|x-v\|^2,
\qquad
\Delta(x,\theta):=\mathcal{L}(x,\theta)-\mathcal{L}(\bar{x},\theta).
\]
For $x\in\mathcal{F}_{\min}$, optimality of $\bar{x}$ on $\mathcal{F}_{\min}$ gives $\Delta(x,\theta)=f(x)-f(\bar{x})\geq0$.
Now take $x\in\mathcal{P}\setminus\mathcal{F}_{\min}$ and define
\[
r(x):=\frac{f(\bar{x})-f(x)}{\langle a,x\rangle-m^\star}.
\]
Let $y=\symbf{\Pi}_{\mathcal{F}_{\min}}(x)$. Since $\bar{x}=\symbf{\Pi}_{\mathcal{F}_{\min}}(v)$, $(v-\bar{x})^\top(y-\bar{x})\leq0$, and hence
\begin{equation}
\begin{aligned}
\label{difference bound}
f(\bar{x})-f(x)
&=(v-\bar{x})^\top(x-\bar{x})-\tfrac12\|x-\bar{x}\|^2 
\leq (v-\bar{x})^\top(x-y)  
\leq \|v-\bar{x}\|\operatorname{dist}(x,\mathcal{F}_{\min}) \\
\overset{\eqref{eq: tau_face_condition}}{\implies} &f(\bar{x})-f(x) \leq \bar\tau\|v-\bar{x}\|\left(\langle a,x\rangle-m^\star\right).
\end{aligned}
\end{equation}
Thus $r(x)\leq\theta_u$. For every $\theta\geq\theta_u$ and every $x\in\mathcal{P}\setminus\mathcal{F}_{\min}$,
\[
\Delta(x,\theta)
=\left(\langle a,x\rangle-m^\star\right)\left(\theta-r(x)\right)\geq0.
\]
Together with the preceding inequality on $\mathcal{F}_{\min}$, this shows that $\bar{x}$ minimizes $\mathcal{L}(\bullet,\theta)$ over $\mathcal{P}$. Since this minimizer is unique, $x(\theta)=\bar{x}$ for all $\theta\geq\theta_u$.
\end{proof}

\section{Examples of the Three Oracles}\label{sec:examples}
In this section, we give examples with the three oracles available and their applications. We start with the case that the intersection is the probability simplex.

\begin{example}[Nonnegative orthant and structured $(a,b)$]\label{example: simplex}
Let $\mathcal{P} = \mathds{R}^n_+$ and $(a,b)=(\mathbf{1}_n,1)$.
\label{nonnegative orthant}
\end{example}
\textit{a. PO:}
The projection onto the nonnegative orthant is given by
\[
\symbf{\Pi}_{\mathds{R}^n_+}(x) = \max(x, \mathbf{0}_n).
\]

\textit{b. FO:}
\[
m^\star = \min_{x\ge 0}\langle \mathbf{1}_n,x\rangle = 0,\quad
M^\star = \sup_{x\ge 0}\langle \mathbf{1}_n,x\rangle = +\infty,
\]
hence $b=1\in[m^\star, M^\star]$, so the feasible set is nonempty.

\textit{c. BO:} Let $\theta_u = \max_{i\in[n]} v_i$. For $\theta\ge\theta_u$, $v-\theta\mathbf{1}_n\le 0$, so $\max(v_i-\theta,0) = 0$ for all $i \in [n]$ and 
$\phi(\theta_u) = -1 < 0$.

Let $\theta_\ell = \min_{i \in [n]} v_i - 2$. Then $v_i - \theta_\ell \ge 2$ for all $i \in [n]$, giving
$
\phi(\theta_\ell) = \sum_{i=1}^n (v_i - \theta_\ell) - 1 
\ge 2n-1 > 0.
$
Thus $[\theta_\ell,\theta_u]$ is a valid initial bracket for $\phi(\theta)=\sum_{i=1}^n\max(v_i-\theta,0)-1$.
Obviously,
$\mathds{R}^n_+\cap\{x\in\mathds{R}^n\mid\langle\mathbf{1}_n,x\rangle=1\}=\Delta^{n-1}$.

It is well-known that projection onto the probability simplex admits an $\mathcal{O}(n\log n)$ procedure under exact arithmetic \cite{Duchi2008, dai2023, chen2011}. Our framework offers an alternative way of computing the projection. In particular, each iteration of the bisection/SMSM only requires one projection which has cost $\mathcal{O}(n)$. Below, we review an application of simplex projection: $\ell_1$ norm ball projection.
\vspace{0.2 em}

\noindent\textit{Application of Example \ref{example: simplex}: $\ell_1$ norm ball projection.} A classical application of simplex projection is projection onto the $\ell_1$ ball. To make this connection explicit, consider the separate problem
\[
\min_{x\in\mathds{R}^n}\frac12\|x-v\|^2
\quad\text{subject to}\quad \|x\|_1\leq1.
\]
If $\|v\|_1\leq1$, its solution is $x=v$. If $\|v\|_1>1$, the solution lies on the boundary, so the problem is equivalent to
\[
\min_{x\in\mathds{R}^n}\frac12\|x-v\|^2
\quad\text{subject to}\quad \|x\|_1=1.
\]
For fixed magnitudes $y_i=|x_i|$, choosing the sign of $x_i$ to agree with that of $v_i$ cannot increase the objective. Let $s_i=\operatorname{sgn}(v_i)$ when $v_i\neq0$, and choose either sign when $v_i=0$. Writing $x_i=s_i y_i$ gives $y_i\geq0$, $\sum_{i=1}^n y_i=1$, and
\[
\frac12\|x-v\|^2
=\frac12\sum_{i=1}^n\left(y_i-|v_i|\right)^2.
\]
Thus the outside-the-ball case reduces to Example~\ref{nonnegative orthant} with $v$ replaced by $|v|$.

Next, we demonstrate the oracle availability for the general box constraint and $(a,b)$.
\begin{example}[Box constraints with unstructured $(a,b)$]\label{Box constraints}
Let $\mathcal{P}=[\ell,u]=\prod_{i=1}^n[\ell_i,u_i]$, where
$\ell_i\in\mathds{R}\cup\{-\infty\}$,
$u_i\in\mathds{R}\cup\{+\infty\}$, and $\ell_i\leq u_i$ for all
$i\in[n]$, with $\ell_i,u_i\in\mathds{R}$ whenever $a_i\neq0$.
\end{example}

The three oracles for this polyhedron are obtained as follows.

\textit{a. PO:} The projection onto a box is separable and has the closed form
\[
\symbf{\Pi}_{[\ell,u]}(x)=\clip_{[\ell,u]}(x)=\min\{u,\max\{x,\ell\}\}.
\]

\textit{b. FO:} The extreme values are
\[
m^\star=\sum\nolimits_{a_i>0}a_i\ell_i+\sum\nolimits_{a_i<0}a_i u_i,
\qquad
M^\star=\sum\nolimits_{a_i>0}a_i u_i+\sum\nolimits_{a_i<0}a_i\ell_i.
\]
Thus \eqref{primal:gen} is feasible if and only if
$b\in[m^\star,M^\star]$.

\textit{c. BO:} With
\[
x_i(\theta)=\clip_{[\ell_i,u_i]}(v_i-\theta a_i)=\min\{u_i,\max\{v_i-\theta a_i,\ell_i\}\},
\]
define the saturation thresholds
\[
\theta_u
=
\max_{a_i\neq0}
\begin{cases}
\dfrac{v_i-\ell_i}{a_i},&a_i>0,\\
\dfrac{v_i-u_i}{a_i},&a_i<0,
\end{cases}
\qquad
\theta_\ell
=
\min_{a_i\neq0}
\begin{cases}
\dfrac{v_i-u_i}{a_i},&a_i>0,\\
\dfrac{v_i-\ell_i}{a_i},&a_i<0.
\end{cases}
\]
Then, for \(\theta\ge\theta_u\) or \(\theta\le\theta_\ell\), the component \(x_i(\theta)\) is given by
\[
x_i(\theta)\big|_{\theta\ge\theta_u}
=\begin{cases}
\ell_i,&a_i>0,\\
u_i,&a_i<0,\\
\clip_{[\ell_i,u_i]}(v_i),&a_i=0,
\end{cases}
\qquad
x_i(\theta)\big|_{\theta\le\theta_\ell}
=\begin{cases}
u_i,&a_i>0,\\
\ell_i,&a_i<0,\\
\clip_{[\ell_i,u_i]}(v_i),&a_i=0.
\end{cases}
\]
Thus \(\phi(\theta)\) satisfies
\[
\phi(\theta)\big|_{\theta\ge\theta_u}=m^\star-b\le0,\qquad \phi(\theta)\big|_{\theta\le\theta_\ell}
=M^\star-b\ge0.
\]
Consequently, \([\theta_\ell,\theta_u]\) is a valid bound interval.

It is actually known that projection onto the intersection of the box and an unstructured hyperplane admits an $\mathcal{O}(n)$ procedure under exact arithmetic \cite{maculan2003}. Our view offers an alternative way of computing the projection, and each iteration of the bisection/SMSM requires one projection, which has cost $\mathcal{O}(n)$. However, the constants in the big-O of the two cases are very different. Indeed, as we demonstrate in Section \ref{sec:experiments}, our framework yields a much faster numerical procedure.\footnote{The reason might be that there are dictionary operations and recursive median selection in the method in \cite{maculan2003}, while bisection/SMSM only requires more standard numerical operations.} 

Finally, we show the availability of the three oracles for the simplex and general hyperplane, for which we are not aware of any direct procedure under exact arithmetic. 

\begin{example}[Probability simplex and unstructured $(a,b)$]
Let $\mathcal{P} = \Delta^{n-1}$ be the probability simplex, where
\[
\Delta^{n-1} := \{x\in\mathds{R}^n \mid x\geq0,\; \mathbf{1}_n^\top x =1\}.
\]
For the linear constraint $\langle a,x\rangle = b$ to be non-redundant on the probability simplex, we require that the $a_i$ are not all equal.
\end{example}
We provide below the three oracles for this case.

\textit{a. PO:}
Efficient algorithms for projection onto the probability simplex are given in \cite{Duchi2008, dai2023, chen2011}.

\textit{b. FO:}
Since $\mathcal{P}$ is a simplex, the minimum and maximum of a linear function are attained at vertices. Thus $m^\star = \min_{1\leq i\leq n}a_i$ and $M^\star = \max_{1\leq i\leq n}a_i$. Feasibility of $\langle a,x\rangle=b$ over $\mathcal{P}$ holds if and only if $b\in[m^\star,M^\star]$.

\textit{c. BO:}
Define
$I_m:=\{i \in [n]\mid a_i=m^\star\}$ and $J_m:=\{i \in [n]\mid a_i>m^\star\}$. Because the $a_i$ are not all equal, we have $J_m\neq\emptyset$, and the face $\mathcal{F}_{\min}=\arg\min_{x\in \mathcal{P}}a^\top x$ is 
\[
\mathcal{F}_{\min}
=\left\{y\in\mathds{R}_+^n\; \middle|\; \sum_{i\in I_m}y_i=1,\; \forall i\in J_m,\; y_i=0\right\}.
\]
For $x\in\Delta^{n-1}$, let
\[
y_i=
\begin{cases}
x_i+\dfrac{\sum_{j\in J_m}x_j}{|I_m|},&i\in I_m,\\
0,&i\in J_m.
\end{cases}
\]
Then $y\in\mathcal{F}_{\min}$. With $\kappa_{\min}:=\min_{i\in J_m}(a_i-m^\star)>0$,
$\bar\tau:={\kappa_{\min}}^{-1}\sqrt{1+1/{|I_m|}}$, we obtain
\begin{align}
\operatorname{dist}(x,\mathcal{F}_{\min})
&\leq\|x-y\| =\sqrt{\sum_{i\in J_m}x_i^2+
        \frac{(\sum_{i\in J_m}x_i)^2}{|I_m|}} 
\leq\sqrt{1+\frac1{|I_m|}}\sum_{i\in J_m}x_i \leq\bar\tau\left(\langle a,x\rangle-m^\star\right).
\label{estimate_tau}
\end{align}

For the opposite face $\mathcal{F}_{\max}=\arg\max_{x\in \mathcal{P}}a^\top x$, define  $I_M:=\{i\in [n]\mid a_i=M^\star\}$, $J_M:=\{i\in [n]\mid a_i<M^\star\}$
and
$\kappa_{\max}:=\min_{i\in J_M}(M^\star-a_i)>0$, $\hat\tau:={\kappa_{\max}}^{-1}\sqrt{1+1/{|I_M|}}$.
The same construction, now moving the mass on $J_M$ uniformly to $I_M$, gives
\[
\operatorname{dist}(x,\mathcal{F}_{\max})
\leq\hat\tau\left(M^\star-\langle a,x\rangle\right),
\qquad x\in\Delta^{n-1}.
\]

The two face projections are the full vectors determined by
\[
(\bar{x})_{I_m}=\symbf{\Pi}_{\Delta^{|I_m|-1}}(v_{I_m}),
\qquad
(\bar x)_{J_m}=\mathbf0_{|J_m|},
\]
and
\[
(\hat{x})_{I_M}=\symbf{\Pi}_{\Delta^{|I_M|-1}}(v_{I_M}),
\qquad
(\hat x)_{J_M}=\mathbf0_{|J_M|}.
\]
Therefore, Theorem~\ref{thm:asymptotic_gen} gives the finite bounds
\[
\theta_u=\bar\tau\|v-\bar{x}\|,
\qquad
\theta_\ell=-\hat\tau\|v-\hat{x}\|.
\]

\section{Special Case: The Monotone Cone with Box Constraints}
\label{sec:special}
In this section, we instantiate the general framework for the polyhedron $\mathcal{P} = \mathcal{K}_{\geq}^{[\ell,u]}$, where 
\begin{align}
\mathcal{K}_{\geq}^{[\ell,u]} := \{x\in [\ell,u] \mid x_1\ge x_2\ge\cdots\ge x_n\}.
\end{align}
This set appears in many more involved applications, including isotonic regression \cite{Brunk1973, Best1990}, the OWL norm ball \cite{zeng2015, liu2022}, and the Top-$k$-sum sublevel set \cite{Roth2025, pan2025}. We provide explicit projection and feasibility oracles for this structure, followed by multiplier bounds for the unboxed cone and several classical subcases.

\subsection{Projection Oracle: PAV Algorithm}
The projection onto $\mathcal{K}_{\geq}^{[\ell,u]}$ can be computed in $O(n)$ time by a PAV-type algorithm that respects box constraints. The algorithm is described in detail in \cite{kopperschmidt2023pav}. It processes the components in order, merging blocks when the monotonicity is violated, and uses the box constraints to determine block values.

\subsection{Feasibility Oracle}

To implement the feasibility oracle, we consider the following linear optimization oracle problem: 
\begin{align*}
    \min_{x \in \mathds{R}^n} \langle a,x \rangle \quad \text{subject to}\quad x \in \mathcal{K}_{\geq}^{[\ell, u]}. \tag{LOO}\label{LP}
\end{align*}
Once the above admits an efficient solution procedure, the feasibility oracle is immediate.

Although the problem \eqref{LP} can be solved by general-purpose solvers, a specialized algorithm that exploits the monotonicity structure is much more efficient. Below, we first assume a finite optimizer exists and derive the solution structure. We then treat the unbounded case separately below in Lemma~\ref{thm:unbounded} and provide a PAV-type algorithm for solving \eqref{LP}.

\paragraph{Solution structure under a finite optimizer assumption} 

Suppose $x$ is an optimal solution. Because $x$ has components descending from left to right (as $x\in \mathcal{K}_{\geq}^{[\ell, u]}$), we partition the indices into blocks such that, within each block, the component $x_i$ is constant, and the values differ across blocks. 
Denote the $r$-th block (from left to right) as $\mathcal{B}_r = \{j_{r-1}+1,\dots,j_r\}$ (with $j_0=0$). Also denote the sum of coefficients, the joint lower bound, the joint upper bound of the $r$-th block, and the value of $x$ in $r$-th block as $S_r := \sum_{i \in \mathcal{B}_r} a_i$, $L_r := \max_{j\in\mathcal{B}_r}\ell_j$, $U_r := \min_{j\in\mathcal{B}_r}u_j$, and $c_r:=c(S_r,L_r,U_r)$, respectively. 

Note the contribution from $\mathcal{B}_r$ of $x$ to the objective is $\sum_{i\in \mathcal{B}_r}a_i x_i = S_r c_r$. Hence, if $S_r>0$, $c_r = L_r$. And if $S_r < 0$, we have
$c_r=U_r:=\min_{j\in\mathcal{B}_r}u_j$.

Lastly, if $S_r = 0$, then the objective contribution $\sum_{i\in \mathcal{B}_r} a_i x_i = S_rc_r$ is independent of $c_r$. Hence every $c_r\in[L_r, U_r]$ minimizes the isolated block subproblem. For the pooling algorithm below, we select an isolated block minimizer as follows:
\begin{align}
c_r =c(S_r,L_r,U_r) =
\begin{cases}
L_r, & \text{if } S_r > 0,\\
U_r, & \text{if } S_r < 0,\\
\clip_{[L_r,U_r]}(0)\in [L_r, U_r], & \text{if } S_r = 0.
\end{cases}
\label{selected block value}
\end{align}

The above reveals the solution structure given the blocks and the optimizer is finite. To detect unboundedness of \eqref{LP} directly, we use its recession directions, formalized below.

\begin{lemma}\label{thm:unbounded}
Define the index sets
\[
I_u:=\{k\in[n]\mid
\forall i\leq k,\;u_i=+\infty\},\quad I_\ell:=\{k\in[n]\mid
\forall i\geq k,\;\ell_i=-\infty\}.
\]
Assume $\mathcal{K}_{\geq}^{[\ell,u]}\neq\emptyset$. The problem \eqref{LP} is unbounded below if and only if 
\begin{equation}
\left\{
k\in I_u
\;\middle|\;
\sum_{i=1}^k a_i<0
\right\}
\cup
\left\{
k\in I_\ell
\;\middle|\;
\sum_{i=k}^n a_i>0
\right\}
\neq\emptyset.\label{unbounded condition}
\end{equation}
\end{lemma}

\begin{remark}\label{rem:unboundedness-scans}
Note that the conditions
in~\eqref{unbounded condition} can be quickly checked: To check $\left\{
k\in I_u
\;\middle|\;
\sum_{i=1}^k a_i<0
\right\} = \emptyset$, we can scan $k=1,\ldots,n$ while $u_k=+\infty$,
updating $p_k=p_{k-1}+a_k$ with $p_0=0$ and checking whether $p_k <0$. Similarly, to check  $\left\{
k\in I_\ell
\;\middle|\;
\sum_{i=k}^n a_i>0
\right\} = \emptyset$, we scan $k=n,\ldots,1$ while $\ell_k=-\infty$, updating $s_k=s_{k+1}+a_k$ with $s_{n+1}=0$ and checking $s_k>0$. 
Both scans together require $O(n)$ time.
\end{remark}

\begin{proof}
Recall that the recession cone of a nonempty closed convex set
\(\mathcal C\subseteq\mathds R^n\) is
\[
\operatorname{rec}(\mathcal C)
:=
\left\{
d\in\mathds R^n
\;\middle|\;
x+td\in\mathcal C
\quad \forall x\in\mathcal C,\; \forall t\geq0
\right\}.
\]
Since \(\mathcal K_{\geq}^{[\ell,u]}\) is a nonempty polyhedron, homogenizing its
defining inequalities gives
\begin{equation}
\operatorname{rec}\left(\mathcal K_{\geq}^{[\ell,u]}\right)
=
\left\{
d\in\mathds R^n
\;\middle|\;
\begin{array}{l}
d_1\geq d_2\geq\cdots\geq d_n,\\
d_i\leq0 \quad\text{if }u_i<+\infty,\\
d_i\geq0 \quad\text{if }\ell_i>-\infty
\end{array}
\right\}.\label{eq:rec-cone}
\end{equation}

We claim that
\begin{equation}
\operatorname{rec}\left(\mathcal K_{\geq}^{[\ell,u]}\right)
=
\left\{
\sum_{k\in I_u}p_k (\mathbf 1_k,\mathbf 0_{n-k})
-
\sum_{k\in I_\ell}q_k (\mathbf 0_{k-1},\mathbf 1_{n-k+1})
\;\middle|\;
p_k,q_k\geq0
\right\},\label{recession cone}
\end{equation}
where an empty sum is understood to be zero.

Let \(d\in\operatorname{rec}\left(\mathcal K_{\geq}^{[\ell,u]}\right)\). Since \(d_1\geq d_2 \geq\cdots\geq d_n\), we have
\[
p_k:=(d_k)_+-(d_{k+1})_+\geq0,
\qquad
q_k:=(-d_k)_+-(-d_{k-1})_+\geq0,
\]
where $d_0=d_{n+1}=0$. The telescoping identities yield
\[
d
=
\sum_{k=1}^n p_k (\mathbf 1_k,\mathbf 0_{n-k})
-
\sum_{k=1}^n q_k (\mathbf 0_{k-1},\mathbf 1_{n-k+1}).
\]
If \(p_k>0\), then \(d_i>0\) for every \(i\leq k\). The recession-cone
conditions therefore imply \(u_i=+\infty\) for every \(i\leq k\), so
\(k\in I_u\). Similarly, if \(q_k>0\), then \(d_i<0\) for every
\(i\geq k\), which implies \(\ell_i=-\infty\) for every \(i\geq k\),
so \(k\in I_\ell\). Conversely, every \((\mathbf 1_k,\mathbf 0_{n-k})\) with
\(k\in I_u\) and every \(-(\mathbf 0_{k-1},\mathbf 1_{n-k+1})\) with \(k\in I_\ell\)
satisfies \eqref{eq:rec-cone}. This proves the representation \eqref{recession cone}.

A linear objective over a nonempty polyhedron is unbounded below if
and only if its recession cone contains a direction \(d\) such that
\(\langle a,d\rangle<0\) (see \cite[Theorem 1.31]{Hladík2025}). For the above generators,
\[
a^\top (\mathbf 1_k,\mathbf 0_{n-k})
=
\sum_{i=1}^k a_i,
\qquad
-a^\top (\mathbf 0_{k-1},\mathbf 1_{n-k+1})
=
-\sum_{i=k}^n a_i.
\]
Hence, for any \(d\in\operatorname{rec}\left(\mathcal K_{\geq}^{[\ell,u]}\right)\),
\[
\langle a,d\rangle
=
\sum_{k\in I_u}p_k\sum_{i=1}^k a_i
-
\sum_{k\in I_\ell}q_k\sum_{i=k}^n a_i.
\]
Since all \(p_k\) and \(q_k\) are nonnegative, this quantity is
negative for some recession direction \(d\) if and only if \eqref{unbounded condition} holds.
\end{proof}

We have deduced the solution structure (assuming a solution exists) and how to detect unboundedness. What remains is that we do not know the block structure beforehand. To determine the block structure, we must satisfy the monotonicity constraint, which implies $c_{r-1}\geq c_r \geq c_{r+1}$ for any $r$. This leads us to a  PAV-type method: if selected values of two adjacent blocks violate monotonicity, the algorithm should pool those blocks. We describe the exact procedure in Algorithm~\ref{alg:pav} using the stack data structure. In words, we first conduct the two scans in Remark~\ref{rem:unboundedness-scans} and return unbounded if either test succeeds (Line~2). Otherwise, we push each singleton block onto a stack and repeatedly pool the last
two blocks whenever their values violate the nonincreasing order (Lines~4--13). After processing all indices, we assign
each coordinate its block value (Line~14).
\begin{algorithm}[htbp]
\small
\caption{PAV for solving $\min\langle a,x\rangle$ over $\mathcal{K}_{\geq}^{[\ell,u]}$}
\label{alg:pav}
\begin{algorithmic}[1]
\State\textbf{Input:} $a\in\mathds{R}^n$, $\ell_i \in \mathds{R}\cup \{-\infty\}$, $u_i \in \mathds{R}\cup \{+\infty\}$, and $\mathcal{K}_{\geq}^{[\ell,u]}\neq\emptyset$
\State \Return unbounded \textbf{if} either of the two scans in Remark~\ref{rem:unboundedness-scans} certifies unboundedness.
\State $B\gets0$
\For{$i=1,\ldots,n$}
    \State $B\gets B+1$;
    \State $(S_B,L_B,U_B,j_B)\gets(a_i,\ell_i,u_i,i)$
    \State $c_B\gets c(S_B,L_B,U_B)$
    \While{$B>1$ \textbf{and} $c_{B-1}<c_B$}
        \State $(S_{B-1},L_{B-1},U_{B-1},j_{B-1})\gets
        (S_{B-1}+S_B,\max\{L_{B-1},L_B\},
        \min\{U_{B-1},U_B\},j_B)$
        \State $c_{B-1}\gets c(S_{B-1},L_{B-1},U_{B-1})$;
    \State $B\gets B-1$
    \EndWhile
\EndFor
\State Set $j_0\gets0$ and $x_i\gets c_r$ for
$j_{r-1}<i\le j_r$, $r=1,\ldots,B$.
\State \Return $x$
\end{algorithmic}
\end{algorithm}

\begin{theorem}\label{prop:pav-lp}
Assume that $\mathcal{K}_{\geq}^{[\ell,u]}\neq\emptyset$.
Algorithm~\ref{alg:pav} detects whether \eqref{LP} is unbounded
below. If \eqref{LP} is bounded below, it returns an optimal
solution. Its computational complexity is $O(n)$.
\end{theorem}

\begin{proof}

By Lemma~\ref{thm:unbounded}, the two initial scans determine whether \eqref{LP} is unbounded below. Thus, we assume below that \eqref{LP} has a finite solution.

Assume first that all bounds are finite, i.e., all $\ell_i$ and $u_i$ are finite. Define
\begin{equation}
g_i(t):=a_it+\iota_{[\ell_i,u_i]}(t) \quad \text{where} \quad \iota_{[\ell_i,u_i]}(t) = \begin{cases}
    0, & t\in {[\ell_i,u_i]}\\[2mm]
    +\infty, & \text{otherwise}.
\end{cases}
\end{equation}

Thus, Algorithm~\ref{alg:pav} therefore returns an optimal
solution by the correctness of online GPAV
\cite[Theorem~1 and Section~4]{YuXing2016} (Note the cited results require each $g_i$ has a finite minimum).

Now allow infinite bounds for $\ell_i$ and $u_i$. Note that at termination, we have $c_1\geq c_2\geq\cdots\geq c_B$.
If $c_r=+\infty$ or $c_r=-\infty$, monotonicity and
\eqref{selected block value} imply, respectively,
\[
\sum\nolimits_{i=1}^{j_r}a_i<0 \quad (j_r\in I_u),
\qquad\text{or}\qquad
\sum\nolimits_{i=j_{r-1}+1}^{n}a_i>0 \quad (j_{r-1}+1\in I_\ell),
\]
contradicting the first and second scans, respectively.
Hence every final block value is finite, and the algorithm returns
$x\in\mathcal K_{\geq}^{[\ell,u]}$.

Next, set
\[
T_0:=
\max\Bigl(
\{0\}
\cup
\{|\ell_i| \mid \ell_i>-\infty\}
\cup
\{|u_i| \mid u_i<+\infty\}
\Bigr).
\]
For any $T>T_0$, define
\begin{align}
\ell_i^{(T)}:=\max\{\ell_i,-T\},
\qquad
u_i^{(T)}:=\min\{u_i,T\}.
\label{eq: trunated_bounds}
\end{align}
Pick any 
$z \in \mathcal K_{\geq}^{[\ell,u]}$, and project it to $[-T,T]^n$ (which sets each entry to the nearest value in $[-T,T]$). Note that the projection is still in the 
truncated feasible set $\mathcal K_{\geq}^{[\ell^{(T)},u^{(T)}]}$. Hence $\mathcal K_{\geq}^{[\ell^{(T)},u^{(T)}]}$ is nonempty.

We claim that the original and truncated runs perform the same $x$ for any $T>T_0$. Under this claim,  
given any $z\in\mathcal K_{\geq}^{[\ell,u]}$, choose $T>\max\{T_0,\|z\|_\infty\}$. Then the
original and truncated runs return the same vector $x$. Note $z$ is also feasible for the truncated finite-bound problem. The
finite-bound result therefore gives $\langle a,x\rangle\leq\langle a,z\rangle$. Since $z$ was arbitrary, $x$ is optimal for \eqref{LP}.

We show the claim as follows. For every consecutive block (in the algorithm run for the original problem) with $L_r\leq U_r$, let
$c_r^{(T)}$ denote the value obtained from
\eqref{selected block value} using the truncated bounds \eqref{eq: trunated_bounds}. Since every
finite $L_r$ and $U_r$ belongs to $(-T,T)$,
we have $c_r^{(T)}
=\clip_{[-T,T]}(c_r)$. Consequently,
\[
c_r<c_{r+1}
\quad\Longleftrightarrow\quad
c_r^{(T)}<c_{r+1}^{(T)}.
\]
Induction over the block insertions and pooling operations therefore
shows that the original and truncated runs perform the same poolings.

Finally, there are $n$ block insertions and at most $n-1$ pooling
operations. Each block update takes $O(1)$ time, while the two initial
scans and the final assignment take $O(n)$ time. Hence the overall
computational complexity is $O(n)$.
\end{proof}

\subsection{Examples of Bound oracles}\label{sec: monotone_cone_examples}
In this section, we investigate several practical examples mentioned in the introduction (see Section \ref{sec:introduction}) and provide the bound oracles. We provide a bound oracle for a general closed convex cone which covers $\mathcal{K}_{\ge}$ under a nondegenerate condition on $a$, which might be of independent interest. 

\begin{example}[OWL norm ball \cite{zeng2015, liu2022}]\label{OWL case}
Let
\[
\Omega_w(z):=\sum_{i=1}^n w_i|z|_{(i)},
\qquad
w_1\geq w_2 \geq\cdots\geq w_n\geq0,\quad w_1>0,
\]
and assume $r>0$. Consider the projection onto the OWL norm ball
\[
\mathcal{B}_{\Omega_w}(r)
:=\{z\in\mathds{R}^n\mid\Omega_w(z)\leq r\}.
\]
\end{example}
If $\Omega_w(v)\leq r$, then $v$ is already feasible and its projection is $v$. If $\Omega_w(v)>r$, the constraint is active. Sorting the absolute values of $v$ reduces the problem to
\[
\min_{x\in\mathds{R}^n}\frac12\|x-|v|^\downarrow\|^2
\quad\text{subject to}\quad
x\in\mathcal{K}_{\geq}^{+},\qquad
\langle w,x\rangle=r.
\]
The projection in the original coordinates is recovered from
the solution by applying the inverse permutation and restoring
the signs. Following the derivation in \cite[Proposition 5]{liu2022}, we obtain
\[
\theta_\ell
=
\frac{\langle |v|^\downarrow,w\rangle-r}{\|w\|^2},
\qquad
\theta_u
=
\frac{\|v\|^2}{4r}.
\]

\begin{example}[Ordered simplex]\label{ordered_simplex}
$(\ell,u) = (\mathbf{0}_n,\mathbf{1}_n)$, $(a,b) = (\mathbf{1}_n,1)$. Then the problem reduces to the projection onto the simplex:
\begin{equation}
\min_{x \in \mathds{R}^n} \frac{1}{2} \|x - v\|^2\quad \text{subject to}\quad x \in \Delta_{\geq}^{n-1},
\end{equation}
where $\Delta_{\geq}^{n-1} := \{x \in \mathds{R}^n \mid \mathbf{1}_n^\top x = 1, \; x_1 \geq x_2 \geq \dots \geq x_n \geq 0 \}$ is the ordered simplex. 
\end{example}
Adapting the argument in Example~\ref{OWL case} with $w=\mathbf{1}_n$
and $r=1$ gives the bracket
\[
\theta_\ell=\frac{\mathbf{1}_n^\top v-1}{n},
\qquad
\theta_u=\frac{\|v\|^2}{4}.
\]
We also give alternative bounds in Appendix~\ref{app:ordered-simplex}.

\begin{example}[Top-$k$-sum sublevel set \cite{Roth2025, pan2025}]\label{Top-k-sum case}
Consider the projection onto the Top-$k$-sum sublevel set:
\[
\min_{x \in \mathds{R}^n} \frac{1}{2} \|x - v\|^2 \quad
\text{subject to} \quad  x \in \mathcal{B}_{\mathsf{T}_{(k)}}(r) := \left\{x \in \mathds{R}^n \;\middle|\; \mathsf{T}_{(k)}(x) := \sum_{i=1}^{k} x_{(i)}  \le r\right\},
\]
where $k \in [n]$ and $r \in \mathds{R}$. If $v=v^\downarrow$ is sorted in descending order, the problem reduces to
\[
\min_{x \in \mathds{R}^n} \frac{1}{2} \|x - v^\downarrow\|^2 \quad
\text{subject to} \quad x_1 \geq x_2 \geq \cdots \geq x_n,\; \sum_{i=1}^{k} x_i \le r.
\]
\end{example}
If $\mathsf{T}_{(k)}(v) \leq r$, then the optimal solution is $x = v^\downarrow$.  
If $\mathsf{T}_{(k)}(v) > r$, the optimum is attained on the boundary, and the problem becomes
\[
\min_{x \in \mathds{R}^n} \frac{1}{2} \|x - v^\downarrow\|^2 \quad
\text{subject to} \quad x \in \mathcal{K}_{\geq},\; \langle  a,x\rangle = r,
\]
where
$a:=(\mathbf{1}_k,\mathbf{0}_{n-k})\in\mathds{R}^n$. Moreover, $\symbf{\Pi}_{\mathcal{K}_{\geq}}(a)=a$ and $\symbf{\Pi}_{\mathcal{K}_{\geq}}(-a)=-\frac{k}{n}\mathbf{1}_n$. Since $\mathsf{T}_{(k)}(v)>r$, we have
\[
\phi(0)=\mathsf{T}_{(k)}(v)-r>0,
\qquad
r<\mathsf{T}_{(k)}(v)\leq\sqrt{k}\|v\|.
\]
To this end, we state the following theorem, which gives the upper bound, whose proof is at the end of the section. 
\begin{theorem}\label{thm:bounds}
Let $\mathcal P=\mathcal K\subseteq\mathds{R}^n$ be a nonempty closed convex cone, and let $x(\theta)$ and $\phi(\theta)$ be as in Section~\ref{sec:root-finding}. Assume that \eqref{primal:gen} is feasible for every $b\in\mathds{R}$. Set
\[
\theta_u=
\max\left\{0,\frac{\|a\|\|v\|-b}{\|\symbf{\Pi}_{\mathcal K}(-a)\|^2}\right\}+1,
\qquad
\theta_\ell=
-\max\left\{0,\frac{\|a\|\|v\|+b}{\|\symbf{\Pi}_{\mathcal K}(a)\|^2}\right\}-1.
\]
Then $\phi(\theta_\ell)>0>\phi(\theta_u)$.
\end{theorem}
The upper bound in Theorem~\ref{thm:bounds} therefore yields
the bracket
\[
\theta_\ell=0,
\qquad
\theta_u=\frac{n(\sqrt{k}\|v\|-r)}{k^2}+1.
\]
Indeed,
we have $
\phi(\theta_u)
\leq-\frac{k^2}{n}\theta_u+\sqrt{k}\|v\|-r
=-\frac{k^2}{n}<0.
$

\begin{proof}[Proof of Theorem \ref{thm:bounds}]
The feasibility assumption implies that $\langle a,\bullet\rangle$
takes both positive and negative values on $\mathcal K$.
Thus neither $a$ nor $-a$ belongs to the polar cone $\mathcal K^\circ$,
and hence $\|\symbf{\Pi}_{\mathcal K}(-a)\|,\|\symbf{\Pi}_{\mathcal K}(a)\|>0$.

Recall that Moreau's decomposition yields 
$a = \symbf{\Pi}_{\mathcal{K}}(a)+ \symbf{\Pi}_{\mathcal{K}^\circ} (a)$ and  
$\langle \symbf{\Pi}_{\mathcal{K}}(a), \symbf{\Pi}_{\mathcal{K}^\circ} (a)\rangle=0$, and similarly for $-a$. Using these decompositions, we have
\[
\langle a,\symbf{\Pi}_{\mathcal K}(-a)\rangle=-\|\symbf{\Pi}_{\mathcal K}(-a)\|^2,
\qquad
\langle a,\symbf{\Pi}_{\mathcal K}(a)\rangle=\|\symbf{\Pi}_{\mathcal K}(a)\|^2.
\]
By nonexpansiveness and positive homogeneity of the projector,
for every $t\geq0$,
\[
\|x(t)-t\symbf{\Pi}_{\mathcal K}(-a)\|\leq\|v\|,
\qquad
\|x(-t)-t\symbf{\Pi}_{\mathcal K}(a)\|\leq\|v\|.
\]
Consequently, Cauchy--Schwarz yields
\begin{align*}
\phi(t)
&= -t\|\symbf{\Pi}_{\mathcal K}(-a)\|^2+\langle a,x(t)-t\symbf{\Pi}_{\mathcal K}(-a)\rangle-b
 \leq -t\|\symbf{\Pi}_{\mathcal K}(-a)\|^2+\|a\|\|v\|-b,\\
\phi(-t)
&= t\|\symbf{\Pi}_{\mathcal K}(a)\|^2+\langle a,x(-t)-t\symbf{\Pi}_{\mathcal K}(a)\rangle-b
 \geq t\|\symbf{\Pi}_{\mathcal K}(a)\|^2-\|a\|\|v\|-b.
\end{align*}
Applying these inequalities with $t=\theta_u$ and
$t=-\theta_\ell$, respectively, gives
\[
\phi(\theta_u)\leq-\|\symbf{\Pi}_{\mathcal K}(-a)\|^2<0,
\qquad
\phi(\theta_\ell)\geq \|\symbf{\Pi}_{\mathcal K}(a)\|^2>0.
\]
This proves the claim.
\end{proof}

\section{Application: Proximal Bundle with Two Cuts}\label{sec:bundle}
The proximal bundle method (PBM) solves a problem of the form $\min_{x \in \mathcal{P}} F(x)$,   where $F:\mathds{R}^n \rightarrow \mathds{R}$ is convex. It is well-known that PBM is a powerful alternative to naive subgradient methods for nonsmooth problems. We refer the interested reader to \cite{diaz2023, liao2026} 
for general PBM and Appendix ~\ref{app:bundle-details} for the details of PBM with two cuts. In the following, we consider PBM with two cuts, where at iteration $k$ the model is
\[
\widetilde{F}_k(x) := \max\{\langle a_k^1 , x \rangle + b_k^1, \langle a_k^2 , x \rangle + b_k^2 \},
\]
with $(\langle a_k^1,x\rangle+b_k^1,\langle a_k^2,x\rangle+b_k^2)=(\ell_k^{\mathsf{cur}}(x),\ell_k^{\mathsf{agg}}(x))$, where $\ell_k^{\mathsf{cur}}$ is the most recent oracle cut and $\ell_k^{\mathsf{agg}}$ is an aggregate plane carrying forward information from the preceding model.

The main computational bottleneck of PBM
at each iteration is solving
\begin{equation}
z_{k+1} = \argmin_{x \in \mathcal{P}}\left\{ \widetilde{F}_k(x) + \frac{1}{2\rho}\|x - x_k\|^2 \right\}, \tag{SP}\label{SP}
\end{equation}
where $\rho>0$ is the proximal parameter. We shall show how this problem can be solved using our framework. Note that because of the polyhedron $\mathcal P$, this problem does not admit an explicit solution as in the unconstrained case. 

By strong duality, solving \eqref{SP} at iteration $k$ reduces to
maximizing a dual function over $\theta\in[0,1]$.
For each $\theta\in[0,1]$, define
\begin{equation}
\widetilde{x}(\theta)
:=
\argmin_{x\in\mathcal P}
\left\|
x-
\left(
x_k-\rho\bigl(\theta a_k^1+(1-\theta)a_k^2\bigr)
\right)
\right\|^2
=
\symbf{\Pi}_{\mathcal P}
\left(
x_k-\rho\bigl(\theta a_k^1+(1-\theta)a_k^2\bigr)
\right).
\label{eq:xtheta}
\end{equation}
\begin{proposition}
\label{three cases}
The unique solution $z_{k+1}$ of \eqref{SP} is obtained by evaluating the following cases, taking the first that applies:
\begin{enumerate}
    \item If $\langle a_k^1 , \widetilde{x}(1) \rangle + b_k^1 \geq \langle a_k^2 , \widetilde{x}(1) \rangle + b_k^2$, then $z_{k+1} = \widetilde{x}(1)$, $\theta_k = 1$.
    \item If $\langle a_k^2 , \widetilde{x}(0) \rangle + b_k^2 \geq \langle a_k^1 , \widetilde{x}(0) \rangle + b_k^1$, then $z_{k+1} = \widetilde{x}(0) $, $\theta_k = 0$.
\item Otherwise, set 
\begin{equation}\label{eq: bundle_vab}
v:=x_k-\rho a_k^2,\qquad
a:=\rho(a_k^1-a_k^2),\qquad
b:=\rho(b_k^2-b_k^1).
\end{equation}Then $z_{k+1}$ is the unique solution for \eqref{primal:gen} with the $(v,a,b)$ in \eqref{eq: bundle_vab} whose PO is $\symbf{\Pi}_{\mathcal{P}}$, FO returns true, and BO returns $[0,1]$.
\end{enumerate}
\end{proposition}

\begin{proof}
The objective in \eqref{SP} is strongly convex, so the minimizer is unique.

\textbf{Case 1.} Assume $\langle a_k^1 , \widetilde{x}(1) \rangle + b_k^1 \geq \langle a_k^2, \widetilde{x}(1) \rangle + b_k^2$.
For any $x\in\mathcal{P}$, we have
\begin{align*}
\widetilde{F}_k(x) + \frac{1}{2\rho}\|x-x_k\|^2 
&\ge \langle a_k^1,x \rangle + b_k^1 + \frac{1}{2\rho}\|x-x_k\|^2 \\
&\ge \langle a_k^1,\widetilde{x}(1) \rangle +b_k^1 + \frac{1}{2\rho}\|\widetilde{x}(1)-x_k\|^2
\\
&= \widetilde{F}_k(\widetilde{x}(1)) + \frac{1}{2\rho}\|\widetilde{x}(1)-x_k\|^2.
\end{align*}
Hence $\widetilde{x}(1)$ attains the lower bound and is optimal with the dual variable $\theta_k = 1$.

\textbf{Case 2.} This follows by symmetry, swapping the roles of $(a_k^1,b_k^1)$ and $(a_k^2,b_k^2)$. 

\textbf{Case 3.} We set
\[
v:=x_k-\rho a_k^2,\qquad
a:=\rho(a_k^1-a_k^2),\qquad
b:=\rho(b_k^2-b_k^1).
\]
The two cuts coincide on $\langle a,x\rangle=b$, where
\[
\widetilde F_k(x)+\frac{1}{2\rho}\|x-x_k\|^2
=\frac{1}{2\rho}\|x-v\|^2+C,
\]
and $C:=b_k^2+\langle a_k^2,x_k\rangle-\frac{\rho}{2}\|a_k^2\|^2$ is independent of $x$. Thus the restriction of \eqref{SP} to this hyperplane
is equivalent to \eqref{primal:gen} with the above $(v,a,b)$.

By \eqref{eq:xtheta},
$\symbf{\Pi}_{\mathcal P}(v-\theta a)=\widetilde{x}(\theta)$.
The failed endpoint tests give $\phi(0)>0>\phi(1)$,
where $\phi(\theta):=\langle a,\widetilde{x}(\theta)\rangle-b$. Continuity guarantees a root $\theta_k\in[0,1]$ and hence feasibility. Thus PO is $\symbf{\Pi}_{\mathcal P}$, FO is supplied by this endpoint certificate, and BO
returns $[0,1]$. The optimality of $\widetilde{x}(\theta_k)$ for \eqref{SP} is verified in Appendix~\ref{app:bundle-details}.
\end{proof}

\section{Numerical Results}\label{sec:experiments}
In this section, we first benchmark projection onto intersections of a box and a hyperplane. We then compare SMSM, a secant method variant \cite{liu2022}, with a QP solver for solving the subproblem in the two-cut PBM on a simulated simplex-constrained least-absolute-deviations regression problem. \footnote{Following Algorithm~1 of \cite{liu2022}, we set the parameters $\eta=0.4$ and $\xi=0.1$ for SMSM in all numerical experiments.}

\subsection{Box-Constrained Projection}
We consider $n\in\{10^2,10^3\}$, the box $[-1,1]^n$,
and $v=(2,-2,0,\ldots,0)^\top$. For $\delta>0$, set
\[
a=
\frac{1}{\sqrt{1+\delta^2}}\left(1,\frac{\delta}{\sqrt{n-1}},\dots,
\frac{\delta}{\sqrt{n-1}}\right)^\top,
\qquad
b=a_1+a_2/2.
\]

For $\delta=0.1$, the hyperplane is nearly parallel to the active box
face $x_1=1$, since the angle between their normals is
$\arccos(a_1)=\arctan(\delta)$. The choice
$\delta=\sqrt{n-1}$ provides a contrasting, better-conditioned
setting. 

For $n\ge4$, the unique solution and a corresponding multiplier are
\[
x^\star=\left(1,-1,\frac{3}{2(n-2)},\dots,\frac{3}{2(n-2)}\right)^\top,
\qquad
\theta^\star=-\frac{3}{2(n-2)a_2},
\]
with the optimal objective $\frac12\|x^\star-v\|^2=\frac{8n-7}{8(n-2)}$, which does not depend on $\delta$.

Table~\ref{tab:box} compares five methods: the safeguarded modified secant method
(SMSM) \cite{liu2022}, bisection method, Dykstra's alternating projection
\cite{Dykstra1986}, QP (CVXPY/ECOS) \cite{ecos,diamond2016cvxpy}, and the BoxProjection algorithm
\cite{maculan2003}. The solution error is
measured by $\|x-x^\star\|$, where $x^\star$ is given above.

Under our framework, SMSM achieves the best accuracy against $x^\star$ and the minimum time.  

\begin{table}[h]
\centering
\footnotesize
\caption{Box-projection results over 20 runs. The reported time is the
median, with sample standard deviation (SD).}
\label{tab:box}
\setlength{\tabcolsep}{4pt}
\begin{tabular}{c c l c c c c}
\toprule
$\delta$ & $n$ & Method & Median time (s) & Time SD (s) & Objective & Error vs.\ $x^\star$ \\
\midrule
\multirow{10}{*}{0.1}
    & \multirow{5}{*}{$10^2$}
    & \textbf{SMSM} & $\symbf{7.6708\times10^{-5}}$ & $5.42\times10^{-6}$ & 1.011479592 & $5.86\times10^{-14}$ \\
    & & Bisection & $2.1129\times10^{-4}$ & $5.47\times10^{-5}$ & 1.011479581 & $7.23\times10^{-8}$ \\
    & & Dykstra \cite{Dykstra1986} & $2.2332\times10^{-2}$ & $1.84\times10^{-3}$ & 1.011479577 & $1.01\times10^{-7}$ \\
    & & QP (ECOS) \cite{ecos} & $5.2404\times10^{-3}$ & $1.09\times10^{-4}$ & 1.011479592 & $2.13\times10^{-10}$ \\
    & & BoxProjection \cite{maculan2003} & $5.0608\times10^{-4}$ & $1.25\times10^{-5}$ & 1.011479592 & $1.58\times10^{-13}$ \\
\cmidrule{2-7}
    & \multirow{5}{*}{$10^3$}
    & \textbf{SMSM} & $\symbf{1.0140\times10^{-4}}$ & $1.91\times10^{-6}$ & 1.001127255 & $4.27\times10^{-13}$ \\
    & & Bisection & $1.9712\times10^{-4}$ & $5.23\times10^{-6}$ & 1.001127254 & $1.23\times10^{-8}$ \\
    & & Dykstra \cite{Dykstra1986} & $3.1186\times10^{-2}$ & $2.03\times10^{-4}$ & 1.00112725 & $9.97\times10^{-8}$ \\
    & & QP (ECOS) \cite{ecos}& $1.7525\times10^{-2}$ & $4.45\times10^{-4}$ & 1.001127255 & $5.43\times10^{-10}$ \\
    & & BoxProjection \cite{maculan2003} & $4.9147\times10^{-3}$ & $5.77\times10^{-5}$ & 1.001127255 & $1.09\times10^{-12}$ \\
\midrule
\multirow{10}{*}{$\sqrt{n-1}$}
    & \multirow{5}{*}{$10^2$}
    & \textbf{SMSM} & $\symbf{3.8500\times10^{-5}}$ & $1.21\times10^{-6}$ & 1.011479592 & $1.55\times10^{-16}$ \\
    & & Bisection & $1.4792\times10^{-4}$ & $7.65\times10^{-7}$ & 1.011479591 & $3.10\times10^{-9}$ \\
    & & Dykstra \cite{Dykstra1986} & $8.0709\times10^{-5}$ & $1.26\times10^{-6}$ & 1.011479592 & $4.85\times10^{-10}$ \\
    & & QP (ECOS) \cite{ecos} & $5.2613\times10^{-3}$ & $1.24\times10^{-4}$ & 1.011479592 & $6.48\times10^{-10}$ \\
    & & BoxProjection \cite{maculan2003} & $4.3658\times10^{-4}$ & $3.78\times10^{-5}$ & 1.011479592 & $1.61\times10^{-14}$ \\
\cmidrule{2-7}
    & \multirow{5}{*}{$10^3$}
    & \textbf{SMSM} & $\symbf{5.5208\times10^{-5}}$ & $1.43\times10^{-6}$ & 1.001127255 & $1.24\times10^{-15}$ \\
    & & Bisection & $2.2435\times10^{-4}$ & $1.24\times10^{-5}$ & 1.001127254 & $4.91\times10^{-9}$ \\
    & & Dykstra \cite{Dykstra1986} & $7.3853\times10^{-5}$ & $8.30\times10^{-7}$ & 1.001127254 & $3.80\times10^{-10}$ \\
    & & QP (ECOS) \cite{ecos} & $1.5518\times10^{-2}$ & $2.74\times10^{-4}$ & 1.001127255 & $1.68\times10^{-10}$ \\
    & & BoxProjection \cite{maculan2003} & $4.2749\times10^{-3}$ & $2.86\times10^{-5}$ & 1.001127255 & $2.24\times10^{-13}$ \\
\bottomrule
\end{tabular}
\end{table}

\subsection{Simplex-Constrained LAD Regression}
Consider a regression task with 
input-output data $\{(x_j,y_j)\}_{j=1}^n\subseteq\mathds{R}^m\times\mathds{R}$ and the optimization problem
\[
\min_{\sigma\in\Delta^{m-1}}
F(\sigma):=\sum_{j=1}^n|y_j-x_j^\top\sigma|,
\]
where
$\Delta^{m-1}
=\{\sigma\in\mathds{R}^m\mid
\sigma\geq0,\; \mathbf1_m^\top\sigma=1\}$.
We generate the data with Gaussian $x_j$ and additive Cauchy noise. See data generation details in Appendix~\ref{app:experimental-setup}.

We solve the Case~3 inner problem using SMSM following our framework and compare it against a generic solver, OSQP \cite{osqp}, with CVXPY modeling \cite{diamond2016cvxpy}.

Table~\ref{tab:comparison} reports the objective value, iteration count, and end-to-end
time of the whole two-cut PBM with SMSM and OSQP for the Case 3 inner problem across problem sizes. Each entry is given as the first quartile ($Q_1$)/median ($Q_2$)/third quartile ($Q_3$) over the 20 replications. CVXPY modeling and OSQP solution time are included in the QP timing.

Again, under our framework, SMSM attains comparable objective values in substantially less time.  

\begin{table}[H]
\centering
\footnotesize
\setlength{\tabcolsep}{3.4pt}
\caption{Comparison of SMSM and OSQP across problem sizes. Each entry is $Q_1$/$Q_2$/$Q_3$ over 20 replications.}
\label{tab:comparison}
\begin{tabular}{c c l c c c c c c c c c}
\toprule
 & & & \multicolumn{3}{c}{LAD objective} & \multicolumn{3}{c}{Iterations} & \multicolumn{3}{c}{Total time per run (s)} \\
\cmidrule(lr){4-6} \cmidrule(lr){7-9} \cmidrule(lr){10-12}
$n$ & $m$ & Method & $Q_1$ & $Q_2$ & $Q_3$ & $Q_1$ & $Q_2$ & $Q_3$ & $Q_1$ & $Q_2$ & $Q_3$ \\
\midrule
\multirow{2}{*}{100} & \multirow{2}{*}{60}
    & \textbf{SMSM} & 250.66 & 306.65 & 434.72 & 930.00 & 1463.50 & 2785.25 & 0.0596 & \textbf{0.0838} & 0.1856 \\
    & & OSQP & 250.66 & 306.65 & 434.72 & 967.00 & 1414.50 & 2786.00 & 2.9846 & 4.0248 & 7.7236 \\
\cmidrule{2-12}
\multirow{2}{*}{500} & \multirow{2}{*}{80}
    & \textbf{SMSM} & 1958.96 & 2468.32 & 3026.24 & 294.50 & 422.00 & 836.00 & 0.0605 & \textbf{0.1027} & 0.2677 \\
    & & OSQP & 1958.96 & 2468.32 & 3026.24 & 294.50 & 422.00 & 836.00 & 1.7155 & 3.1059 & 6.1682 \\
\cmidrule{2-12}
\multirow{2}{*}{1000} & \multirow{2}{*}{90}
    & \textbf{SMSM} & 3853.06 & 5528.28 & 9954.60 & 228.25 & 481.50 & 766.25 & 0.0544 & \textbf{0.1303} & 0.1990 \\
    & & OSQP & 3853.06 & 5528.28 & 9954.60 & 228.25 & 481.50 & 766.25 & 1.5467 & 2.9558 & 4.4959  \\
\bottomrule
\end{tabular}
\end{table}
\section{Conclusion}\label{sec:conclusion}
We have presented a general framework for projecting a point onto the intersection of a polyhedron and a hyperplane. The problem is reduced to finding a root of a scalar continuous non-increasing function. We identify three oracles that enable many root-finding procedures: (i) A feasibility oracle first determines whether the intersection is nonempty; (ii) when it is nonempty, a bound oracle supplies a bracketing interval; and (iii) a projection oracle enables function evaluation for bisection or another scalar root-finding method to compute the projection.

We then specialized the framework to many well-known polyhedra and structured hyperplanes, including the polyhedron $\mathcal{K}_{\geq}^{[\ell,u]}$, for which projection and linear-optimization oracles can be implemented using PAV-type algorithms. 

We also showed how the projection framework can solve the two-cut proximal bundle method, which has \emph{unstructured hyperplanes}. The numerical study includes box--hyperplane projection benchmarks and preliminary timing results for simulated simplex-constrained LAD regression with Cauchy noise. 

\bibliographystyle{plain}
\bibliography{sn-bibliography}

\newpage
\appendix 

\section{Notation}\label{app:notation}
\begin{table}[htbp]
\footnotesize
\centering
\renewcommand{\arraystretch}{1.3}
\caption{Basic notation and conventions.}
\label{tab:notation}
\begin{tabular}{
@{}
>{\centering\arraybackslash}p{0.27\linewidth}
>{\raggedright\arraybackslash}p{0.68\linewidth}
@{}
}
\toprule
Symbol & Definition \\
\midrule

$[n]$
&
$\{1,\ldots,n\}$ for a positive integer $n$.
\\

$\mathds{R}_+^n$
&
$\{x\in\mathds{R}^n\mid x_i\geq0\quad \forall i\in[n]\}$,
the nonnegative orthant.
\\

$\mathbf{0}_n,\mathbf{1}_n$
&
The all-zero vector and the all-ones vector.
\\

$e_i$
&
The $i$-th standard basis
vector in $\mathds{R}^n$
\\

$x_{(i)}$
&
The $i$-th largest component of $x$.
\\

$|x|_{(i)}$
&
The $i$-th largest component of $|x|$.
\\

$x^\downarrow,\ |x|^\downarrow$
&
$x^\downarrow=(x_{(1)},\ldots,x_{(n)})^\top$ and
$|x|^\downarrow=(|x|_{(1)},\ldots,|x|_{(n)})^\top$.
\\

$x_I$
&
The subvector $(x_i)_{i\in I}$ for $I\subseteq[n]$.
\\

$z_+$
&
The componentwise positive part:
$(z_+)_i=\max\{z_i,0\}$.
\\

$[\ell,u]$
&
$\prod_{i=1}^n[\ell_i,u_i]$, where
$-\infty\leq\ell_i\leq u_i\leq+\infty$ for all $i\in[n]$.
\\

$\clip_{[\ell,u]}(x)$
&
$\min\{u,\max\{\ell,x\}\}$, componentwise.
\\

$\mathcal K^\circ$
&
$\{y \in \mathds{R}^n\mid\langle x,y\rangle\leq0
\quad \forall x\in\mathcal K\}$, the polar cone of $\mathcal K$.
\\

$\mathcal K_{\geq}$
&
$\{x\in\mathds{R}^n\mid x_1\geq x_2\geq\cdots\geq x_n\}$.
\\

$\mathcal K_{\geq}^{+}$
&
$\mathcal K_{\geq}\cap\mathds{R}_+^n$.
\\

$\mathcal K_{\geq}^{[\ell,u]}$
&
$\mathcal K_{\geq}\cap[\ell,u]$.
\\

$\langle x,y\rangle,\; \|x\|$
&
The Euclidean inner product and its induced norm.
\\

$\partial f(x)$
&
The subdifferential of $f$ at $x$.
\\

$\operatorname{dist}(x,\mathcal C)$
&
$\inf_{y\in\mathcal C}\|x-y\|$.
\\

$\symbf{\Pi}_{\mathcal C}(x)$
&
$\argmin_{y\in\mathcal C}\tfrac12\|y-x\|^2$, for a nonempty closed
convex set $\mathcal C$.
\\

$\operatorname{rec}(\mathcal C)$
&
$\{
d\in\mathds R^n
\mid
x+td\in\mathcal C
\quad \forall x\in\mathcal C,\; \forall t\geq0
\}$, for a nonempty set $\mathcal C$.
\\

$\mathcal N_{\mathcal C}(x)$
&
$\{z\in\mathds{R}^n\mid\langle z,y-x\rangle\leq0
\quad \forall y\in\mathcal C\}$,  the normal cone to $\mathcal C$ at $x\in\mathcal C$.
\\

\bottomrule
\end{tabular}
\end{table}

\section{Root-Finding Algorithms}
\label{app:root-finding}

The bound oracle provides
$\phi(\theta_\ell)\geq 0\geq\phi(\theta_u)$.
Both algorithms first check the endpoints; if neither is returned, then
$r_\ell>0>r_u$. Algorithm~\ref{alg:bisection} implements standard bisection
\cite[Section~4.3.1]{gautschi2012}.
Algorithm~\ref{alg:smsm} is adapted from
\cite[Algorithm~1]{liu2022}, which uses two safeguard parameters:
$\eta\in(0,\frac12)$ controls the location of a corrective trial point,
whereas $\xi\in(0,1)$ bounds the extrapolation denominator away from zero.

\begin{theorem}[Global convergence of a secant-method variant (SMSM)]
\label{thm:smsm-convergence}
Assume that $\phi(\theta_\ell)>0>\phi(\theta_u)$ with $\theta_u>\theta_\ell$, and let the safeguard parameters satisfy $\eta \in (0,\tfrac{1}{2})$ and $\xi \in (0,1)$. Any infinite sequence $\{\theta_k\}$ generated by SMSM, Algorithm~\ref{alg:smsm}, satisfies
\[
\lim_{k\to\infty}|\phi(\theta_k)|=0,
\qquad
\lim_{k\to\infty}\|x(\theta_k)-x^\star\|=0.
\]
Consequently, for every $\varepsilon_{\mathsf{tol}}>0$, Algorithm~\ref{alg:smsm}
terminates after finitely many iterations with $|\phi(\theta_k)|\leq\varepsilon_{\mathsf{tol}}$.
\end{theorem}
\begin{proof}
After the endpoint tests, assume
$\phi(\theta_\ell)>0>\phi(\theta_u)$. Let
$[\underline\theta_k,\overline\theta_k]$ denote the bracket immediately
before $\theta_k$ is evaluated. The update rules preserve
\[
\phi(\underline\theta_k)>0>\phi(\overline\theta_k),
\qquad
\underline\theta_k<\theta_k<\overline\theta_k.
\]

Moreover, immediately before $\theta_k$ is evaluated, the current
value of $s_k$ satisfies $s_k=\frac{\overline\theta_k-\underline\theta_k}{\theta_k-\underline\theta_k}>1$. Thus
\[
\underline\theta_k\uparrow\underline\theta,
\qquad
\overline\theta_k\downarrow\overline\theta.
\]

If $\overline\theta=\underline\theta$, then continuity gives
$\phi(\theta_k)\to0$. Suppose that
$\overline\theta>\underline\theta$. The ordinary updates labeled in Algorithm~\ref{alg:smsm} satisfy
\begin{alignat*}{2}
\overline\theta_{k+1}-\underline\theta_{k+1}
&=\overline\theta_k-\theta_k
=\frac{s_k-1}{s_k}(\overline\theta_k-\underline\theta_k)
\leq \frac12(\overline\theta_k-\underline\theta_k),
&\quad&(s_k\leq 2)\\
\overline\theta_{k+1}-\underline\theta_{k+1}
&=\theta_k-\underline\theta_k
=\frac{1}{s_k}(\overline\theta_k-\underline\theta_k)
\leq \frac12(\overline\theta_k-\underline\theta_k).
&\quad&(s_k\geq 2)
\end{alignat*}
If a corrective update is followed by a change in the sign of the
residual, the interior safeguard gives
\begin{alignat*}{2}
\overline\theta_{k+2}-\underline\theta_{k+2}
&=\theta_k-\theta_{k+1}
\leq (1-\eta)(\theta_k-\underline\theta_k)
\leq (1-\eta)(\overline\theta_k-\underline\theta_k),
&\quad&(r_k<0,\ r_{k+1}>0)\\
\overline\theta_{k+2}-\underline\theta_{k+2}
&=\theta_{k+1}-\theta_k
\leq (1-\eta)(\overline\theta_k-\theta_k)
\leq (1-\eta)(\overline\theta_k-\underline\theta_k).
&\quad&(r_k>0,\ r_{k+1}<0)
\end{alignat*}
Hence ordinary updates and corrective updates followed by a sign change can each occur only finitely many times; otherwise, \(\overline\theta_k-\underline\theta_k \to 0\), i.e., \(\overline\theta=\underline\theta\), contradicting \(\overline\theta>\underline\theta\). Therefore, the residual can change sign only finitely many times, so it eventually has a constant sign.

Suppose the residuals are eventually positive; the negative case is symmetric.
Then $\overline\theta_k=\overline\theta$ eventually,
$\underline\theta_k=\theta_{k-1}$ for all sufficiently large $k$, and
$\theta_k\uparrow\underline\theta$.

Since ordinary updates occur only finitely often, all sufficiently
large updates are corrective. The interior safeguard is eventually inactive. Otherwise, it is
active along an infinite subsequence $\{k_j\}$, and
\[
\lim_{j \to \infty}(\theta_{k_j+1}-\theta_{k_j})
=
(1-\eta)(\overline\theta-\underline\theta)>0,
\]
contradicting the convergence of $\{\theta_k\}$.

Continuity gives $\phi(\underline\theta)\geq0$. If
$\phi(\underline\theta)>0$, then the lower-endpoint residual used by
the algorithm is $\phi(\theta_{k-1})$ for all sufficiently large $k$,
and hence
\[
\lim_{k\to \infty}\frac{\phi(\theta_{k-1})}{\phi(\theta_k)}-1
=0.
\]
Thus the denominator safeguard eventually selects $\xi$, and
\[
\theta_{k+1}-\theta_k
=
(\theta_k-\theta_{k-1})/\xi.
\]
Since $\xi\in(0,1)$, the positive increments on the right cannot
converge to zero, contradicting the convergence of $\{\theta_k\}$.
Therefore,
\[
\phi(\underline\theta)=0
\qquad\text{and}\qquad
\lim_{k\to \infty}\phi(\theta_k)=0.
\]
Consequently, in every case, $\theta_k$ converges to some
$\bar\theta$ satisfying $\phi(\bar\theta)=0$. By the continuity of
$x(\bullet)$ and the characterization preceding \eqref{f_eq_gen},
\[
\lim_{k\to\infty}x(\theta_k)=x(\bar\theta)=x^\star.
\]
The finite-tolerance conclusion follows from
$\lim_{k\to \infty}|\phi(\theta_k)|=0$.
\end{proof}
\begin{algorithm}[H]
\small
\caption{Safeguarded modified secant method (SMSM) for solving
\eqref{f_eq_gen}}
\label{alg:smsm}
\begin{algorithmic}[1]
\State\textbf{Input:} PO with $\symbf{\Pi}_{\mathcal P}$, BO with
$[\theta_\ell,\theta_u]$, tolerance $\varepsilon_{\mathsf{tol}}>0$, and
safeguard parameters $\eta\in(0,\tfrac12)$ and $\xi\in(0,1)$
\State $x\gets\symbf{\Pi}_{\mathcal P}(v-\theta_\ell a)$,\quad
$r_\ell\gets\langle a,x\rangle-b$
\State \Return $(x,\theta_\ell)$ \textbf{if} $|r_\ell|\leq\varepsilon_{\mathsf{tol}}$ 

\State $x\gets\symbf{\Pi}_{\mathcal P}(v-\theta_u a)$,\quad
$r_u\gets\langle a,x\rangle-b$
\State \Return $(x,\theta_u)$ \textbf{if} $|r_u|\leq\varepsilon_{\mathsf{tol}}$ 

\State $k\gets1$,\quad
$s_k\gets1-r_u/r_\ell$,\quad
$\theta_k\gets\theta_\ell+(\theta_u-\theta_\ell)/s_k$,\quad
$x\gets\symbf{\Pi}_{\mathcal P}(v-\theta_k a)$,\quad
$r_k\gets\langle a,x\rangle-b$

\While{$|r_k|>\varepsilon_{\mathsf{tol}}$}
    \If{$r_k<0$}
        \If{$s_k\geq2$} \Comment{ordinary update}
            \State $(\theta_u,r_u)\gets(\theta_k,r_k)$,\quad
            $s_{k+1}\gets1-r_u/r_\ell$,\quad
            $\theta_{k+1}\gets
            \theta_\ell+(\theta_u-\theta_\ell)/s_{k+1}$
        \Else \Comment{corrective update}
            \State $\Delta\theta \gets
            (\theta_u-\theta_k)/{\max\{r_u/r_k-1,\xi\}}$,\quad$(\theta_u,r_u) \gets (\theta_k,r_k)$
            \State $\theta_{k+1} \gets
            \max\{\theta_u-\Delta\theta,\,(1-\eta)\theta_\ell+\eta\theta_u\}$,\quad
            $s_{k+1} \gets(\theta_u-\theta_\ell)/(\theta_{k+1}-\theta_\ell)$
        \EndIf
    \Else
        \If{$s_k\leq2$} \Comment{ordinary update}
            \State $(\theta_\ell,r_\ell)\gets(\theta_k,r_k)$,\quad 
            $s_{k+1}\gets1-r_u/r_\ell$,\quad 
            $\theta_{k+1}\gets
            \theta_\ell+(\theta_u-\theta_\ell)/s_{k+1}$
        \Else \Comment{corrective update}
            \State $\Delta\theta \gets
            (\theta_k-\theta_\ell)/
            \max\{r_\ell/r_k-1,\xi\}$,\quad$(\theta_\ell,r_\ell)\gets(\theta_k,r_k)$
            \State$\theta_{k+1}\gets
            \min\{\theta_\ell+\Delta\theta,
            \eta\theta_\ell+(1-\eta)\theta_u\}$,\quad$s_{k+1}\gets
            (\theta_u-\theta_\ell)
            /(\theta_{k+1}-\theta_\ell)$
        \EndIf
    \EndIf

    \State $k\gets k+1$,\quad
    $x\gets\symbf{\Pi}_{\mathcal P}(v-\theta_k a)$,\quad
    $r_k\gets\langle a,x\rangle-b$
\EndWhile

\State \Return $(x,\theta_k)$
\end{algorithmic}
\end{algorithm}
\section{Alternative Bounds for the Ordered Simplex}
\label{app:ordered-simplex}
For this equivalent formulation, define
\[
x(\theta):=\symbf{\Pi}_{\mathcal K_{\geq}^{+}}
(v-\theta\mathbf1_n),
\qquad
\phi(\theta):=\mathbf1_n^\top x(\theta)-1.
\]
For nonconstant $v$, the bounds
\[
\theta_\ell=\min_{i\in[n]}v_i-1/n,
\qquad
\theta_u=\max_{i\in[n]}v_i-1/n
\]
satisfy $\phi(\theta_\ell)>0>\phi(\theta_u)$.

Let $y_0:=\mathbf{1}_n/n$. Then $y_0\in\mathcal{K}_{\geq}^{+}$, $\symbf{\Pi}_{\mathcal{K}_{\geq}^{+}}(y_0)=y_0$, and $\mathbf{1}_n^\top y_0=1$. The PAV block characterization shows that isotonic projection onto $\mathcal{K}_{\geq}^{+}$ is coordinatewise order-preserving:
\[
\symbf{\Pi}_{\mathcal{K}_{\geq}^{+}}(z)\leq\symbf{\Pi}_{\mathcal{K}_{\geq}^{+}}(z')\qquad \text{for } z\leq z'.
\]

Take $\theta_\ell = \min_{i\in[n]} v_i - 1/n$. Then
\[
y = v - \mathbf{1}_n\theta_\ell = v - \mathbf{1}_n \min_{i\in[n]} v_i + \mathbf{1}_n/n \ge \mathbf{1}_n/n = y_0.
\]
Order preservation therefore gives $x(\theta_\ell)=\symbf{\Pi}_{\mathcal{K}_{\geq}^{+}}(y)\geq y_0$, and hence $\phi(\theta_\ell)\geq0$.

The inequality is strict when $v$ is not constant. Indeed, equality would imply $\mathbf{1}_n^\top x(\theta_\ell)=1$ and, because $x(\theta_\ell)\geq y_0$, it would follow that $x(\theta_\ell)=y_0$. Projection optimality would then give
\[
y-y_0\in\mathcal{N}_{\mathcal{K}_{\geq}^{+}}(y_0),
\qquad
\mathcal{N}_{\mathcal{K}_{\geq}^{+}}(y_0)
=\left\{\sum\nolimits_{i=1}^{n-1}\lambda_i(e_{i+1}-e_i)\;\middle |\;\lambda_i\geq0\right\}.
\]
Every vector in this normal cone has zero component sum, whereas
\[
\sum_{i=1}^n(y_i-1/n)=\sum_{i=1}^n v_i - n\min_{i\in[n]} v_i>0,
\]
since $v$ is not constant, a contradiction. Thus $\phi(\theta_\ell)>0$.

Similarly, for $\theta_u=\max_{i\in[n]}v_i-1/n$, we have $v-\theta_u\mathbf{1}_n\leq y_0$, so order preservation gives $x(\theta_u)\leq y_0$. If $\mathbf{1}_n^\top x(\theta_u)=1$, then again $x(\theta_u)=y_0$; however,
\[
\mathbf{1}_n^\top\left(v-\theta_u\mathbf{1}_n-y_0\right)
=\sum_{i=1}^n v_i-n\max_{i\in[n]} v_i<0,
\]
which is incompatible with membership in $\mathcal{N}_{\mathcal{K}_{\geq}^{+}}(y_0)$. Hence $\phi(\theta_u)<0$. If $v$ is constant, the common value $\theta=v_1-1/n$ is already an exact root.

\section{Appendix of Two-Cut Bundle-Method}
\label{app:bundle-details}
\paragraph{Optimality of $\tilde{x}(\theta_k)$ for \eqref{SP} in case 3 of  Proposition~\ref{three cases}} Let $z=\widetilde{x}(\theta_k)$ and
$s_k=\theta_k a_k^1+(1-\theta_k)a_k^2$.
Projection optimality in \eqref{eq:xtheta} gives
\[
0\in \left[\frac{z-x_k}{\rho}
+\theta_k a_k^1+(1-\theta_k)a_k^2
+\mathcal N_{\mathcal P}(z)\right].
\]
Since $\phi(\theta_k)=0$, the two cuts coincide at $z$.
Together with $\theta_k\in[0,1]$, this implies
\[
\theta_k a_k^1+(1-\theta_k)a_k^2
\in\partial\widetilde F_k(z).
\]
Combining these inclusions gives the optimality condition
for \eqref{SP}, hence $z=z_{k+1}$.

\paragraph{Two-Cut Bundle-Method description} Given $z_{k+1}$ and any selected optimal dual variable
$\theta_k\in[0,1]$ from Proposition~\ref{three cases}, define
\[
s_k:=\theta_k a_k^1+(1-\theta_k)a_k^2
\in\partial\widetilde F_k(z_{k+1}).
\]
The stability center is updated according to the step type:
\[
x_{k+1}=
\begin{cases}
z_{k+1}, & \text{if serious step},\\
x_k, & \text{if null step}.
\end{cases}
\]
Thus a null step leaves the stability center unchanged, whereas a serious
step accepts the trial point. In either case, query the oracle at
$z_{k+1}$ to obtain $g_{k+1}\in\partial F(z_{k+1})$ and define
\begin{align}
\ell^{\mathsf{cur}}_{k+1}(x)
&:=F(z_{k+1})+\langle g_{k+1},x-z_{k+1}\rangle,
\label{eq:bundle-current-cut}\\
\ell_{k+1}^{\mathsf{agg}}(x)
&:=\theta_k\bigl(\langle a_k^1,x\rangle+b_k^1\bigr)
+(1-\theta_k)\bigl(\langle a_k^2,x\rangle+b_k^2\bigr).
\label{eq:bundle-aggregate-cut}
\end{align}
Equivalently, their coefficients are
\begin{align*}
(a^1_{k+1},b^1_{k+1})
&=\bigl(g_{k+1},F(z_{k+1})
-\langle g_{k+1},z_{k+1}\rangle\bigr),\\(a_{k+1}^2,b_{k+1}^2)
&=\bigl(s_k,\theta_k b_k^1+(1-\theta_k)b_k^2
\bigr).
\end{align*}
Both affine functions globally underestimate $F$: one is a subgradient cut of $F$, and the other is a convex combination of the old cuts. Hence $\widetilde{F}_{k+1}\le F$ for every $\theta_k\in[0,1]$.
For an exact optimal dual solution, the aggregate plane also satisfies
\[
\ell_{k+1}^{\mathsf{agg}}(x)
=
\widetilde{F}_k(z_{k+1})
+\langle s_k,x-z_{k+1}\rangle.
\]

\section{Experimental Setup}
\label{app:experimental-setup}
\subsection{Box-Constrained Projection}
In our experiments, SMSM and bisection terminate when
$|\langle a,x\rangle-b|\leq 10^{-8}$.
For Dykstra's method~\cite{Dykstra1986}, we terminate when
\[
\max\left\{
|\langle a,x^{k+1}\rangle-b|,
\left\|(|x^{k+1}|-\mathbf{1}_n)_+\right\|_\infty,
\|x^{k+1}-x^k\|_\infty
\right\}
\leq 10^{-8},
\]
where $x^k$ denotes the iterate after a full projection cycle.
For BoxProjection~\cite{maculan2003}, we terminate when
\[
\left|
\sum_{i=1}^n a_i
\min\{1,\max\{-1,v_i-\theta a_i\}\}-b
\right|
\leq 10^{-8}.
\]
We use the same tolerance for its breakpoint comparisons.

\subsection{Simplex-Constrained LAD Regression}
We use $n \in \{100, 500, 1000\}$ and $m = \lfloor30 \log_{10} n \rfloor$, which gives $m \in \{60, 80, 90\}$. The design entries are sampled from
$N(0,1)$. The true vector $\sigma^\star$ has 10 randomly selected
nonzero entries, generated from an exponential distribution and
normalized to sum to one. The responses satisfy
\[
y_j=x_j^\top\sigma^\star+\varepsilon_j,
\qquad
\varepsilon_j\overset{\mathsf{i.i.d.}}{\sim}
\operatorname{Cauchy}(0,1).
\]
The design matrix and $\sigma^\star$ are fixed using seed 42, and 20
paired response vectors are generated using seed 20260818.

Both methods use the same two-cut PBM with fixed $\rho=10^{-3}$,
$\beta=0.1$, and at most $2\times10^4$ outer iterations.
They differ only in the solver used for the Case~3 subproblem: SMSM or OSQP. For SMSM, the inner iteration terminates when $\left|
\langle a_k^1-a_k^2,z_{k+1}\rangle+b_k^1-b_k^2
\right|<10^{-8}$. For OSQP \cite{osqp}, we set its
$\varepsilon_{\mathsf{abs}}=\varepsilon_{\mathsf{rel}}=10^{-8}$ so its solution accuracy matches that of SMSM. 

A serious step is accepted when
\[
F(x_k)-F(z_{k+1})
\geq
\beta\left(F(x_k)-\widetilde F_k(z_{k+1})\right).
\]
To terminate the outer iteration, we use the proximal model gap
\[
G_k:=
F(x_k)-\widetilde F_k(z_{k+1})
-\frac{1}{2\rho}\|z_{k+1}-x_k\|^2,
\]
and stop when
$G_k\leq10^{-10}+10^{-7}\max\{1,|F(x_k)|\}$.

\end{document}